\ifdefined\pdfoutput\pdfoutput=1\fi
\documentclass[11pt]{amsart}

\usepackage[letterpaper,left=1in,right=1in,top=0.9in,bottom=0.9in]{geometry}
\usepackage[T1]{fontenc}
\usepackage{lmodern}
\usepackage{amsmath,amssymb,amsfonts,amsthm}
\numberwithin{equation}{section}
\usepackage{mathrsfs,mathtools}
\usepackage[hidelinks]{hyperref}

\newcommand{\kk}{k}
\newcommand{\QQ}{\mathbb Q}
\newcommand{\ZZ}{\mathbb Z}
\newcommand{\FF}{\mathbb F}
\newcommand{\q}{\mathfrak q}
\newcommand{\h}{\mathfrak h}
\newcommand{\gl}{\mathfrak{gl}}
\newcommand{\U}{U}
\newcommand{\Zp}{Z_{\mathcal{P}}}
\newcommand{\Zsup}{Z_{\mathrm{sup}}}
\newcommand{\Pq}{P_q}
\newcommand{\HC}{\operatorname{HC}}
\newcommand{\barzero}{\bar{0}}
\newcommand{\barone}{\bar{1}}
\newcommand{\Mat}{\operatorname{Mat}}
\newcommand{\diag}{\operatorname{diag}}
\newcommand{\Frac}{\operatorname{Frac}}
\newcommand{\rank}{\operatorname{rank}}
\newcommand{\GL}{\operatorname{GL}}
\newcommand{\longhookrightarrow}{\lhook\joinrel\longrightarrow}

\theoremstyle{plain}
\newtheorem{thm}{Theorem}[section]
\newtheorem{prop}[thm]{Proposition}
\newtheorem{lem}[thm]{Lemma}
\newtheorem{cor}[thm]{Corollary}

\theoremstyle{definition}
\newtheorem{defn}[thm]{Definition}
\newtheorem{setup}[thm]{Setup}

\theoremstyle{remark}
\newtheorem{rem}[thm]{Remark}

\title[Generators and Freeness of the Supercenter]{Generators and Freeness of the Supercenter of the Universal Enveloping Algebra of \(\q(n)\) in Odd Characteristic}
\author{Zhiyang Tan}
\address{School of Mathematical Sciences, East China Normal University, No.~500 Dongchuan Rd., Shanghai 200241, China}
\email{51275500002@stu.ecnu.edu.cn}
\subjclass[2020]{17B50, 17B35, 16S30}
\keywords{queer Lie superalgebra, universal enveloping algebra, restricted Lie superalgebra, \(p\)-center, supercenter, Harish--Chandra projection}
\date{}

\begin{document}

\begin{abstract}
Let \(\q(n)\) be the queer Lie superalgebra over an algebraically closed field of characteristic \(p>2\), let \(\Zp\) be the \(p\)-center of \(U(\q(n))\), and let \(h_1,\ldots,h_n\) be the even diagonal standard basis elements. For each positive odd integer \(j\), let \(q_j\in\ZZ[h_1,\ldots,h_n]\) be the coefficient of \(T^j\) in \(\prod_{i=1}^n(1+h_iT)/(1-h_iT)\); we first construct an even central element in the enveloping algebra over \(\ZZ_{(p)}\) whose unshifted Harish--Chandra image is \(q_j\), and then reduce its coefficients modulo \(p\) to obtain an even central element \(\widehat q_j\in U(\q(n))\). The elements \(\widehat q_j\) with \(1\leq j<np\) and \(j\) odd generate the supercenter over \(\Zp\). The supercenter is a purely even domain and is free of rank \(p^n\) over \(\Zp\).
\end{abstract}

\maketitle

\section{Introduction}\label{sec:introduction}

For the Lie algebra of a simply connected semisimple algebraic group over an algebraically closed field of very good characteristic, the \(p\)-center and the Harish--Chandra center generate the center of its enveloping algebra \cite[Remark~2.2(1)]{ShuZhengRen2025}. For basic classical Lie superalgebras in odd characteristic, Shu, Zheng, and Ren established a birational equivalence between the Zassenhaus varieties of the superalgebra and its even reductive subalgebra \cite[Theorem~2.1]{ShuZhengRen2025}; at the level of distribution algebras of general linear supergroups in positive characteristic, Marko and Zubkov studied the supersymmetric Harish--Chandra image of the center \cite{MarkoZubkov2020}. For the queer Lie superalgebra \(\q(n)\), earlier modular representation theory focused on the reduced enveloping algebras \(U_\chi(\q(n))\) defined by the \(p\)-center \cite{WZ11,RenShuYangZhang2023}; for the modular queer Yangian in characteristic \(p>2\), Chang and Hou recently determined the \(p\)-center and center of \(\mathrm{Y}(\q_1)\) \cite{ChangHou2026}; although Brundan, Comes, and Kujawa construct even central elements of \(U(\q(n))\) in characteristic different from \(2\) via the degenerate affine oriented Brauer--Clifford supercategory \cite[Theorem~4.5 and Proposition~4.6]{BCK2019}, the supercenter of \(U(\q(n))\) has remained undetermined.

In characteristic zero, the center, supercenter, and ghost center of enveloping algebras of basic classical Lie superalgebras are well understood \cite{Musson1997,Gorelik2000}. For \(\q(n)\) over \(\mathbb C\), Sergeev's odd-indexed cyclic elements generate the supercenter of \(U(\q(n))\) \cite[Theorem~1]{Sergeev1983}, and for \(n\geq2\) its unshifted Harish--Chandra image consists of the symmetric polynomials satisfying opposite-pair cancellation \cite[Theorem~13.1]{Gorelik2006QShapovalov}. Recent characteristic-zero work also constructs central generators via quantum immanants and Capelli identities \cite{KashubaMolev2025}, tensor invariants \cite{LuoWang2025,DasPattanayak2025}, and a finite generating set after inverting a Hankel determinant \cite[Theorem~1.2]{DasPattanayak2026}.

Throughout, \(\kk\) is an algebraically closed field of characteristic \(p>2\), \(n\geq 1\), and \(\U=U(\q(n))\). Write \(\Zp\) for the \(p\)-center and \(\Zsup(\U)\) for the supercenter. Set \(R=\ZZ_{(p)}\) and \(U_R=U(\q(n)_R)\), where \(\q(n)_R\) is the queer Lie superalgebra with entries in \(R\) (see Section~\ref{sec:integral-lifts}). Let \(h_i=e_{ii}\) be the even diagonal standard basis elements and \(\HC_R\) the unshifted Harish--Chandra projection. Define \(q_j\in\ZZ[h_1,\ldots,h_n]\) by
\[
Q_n(T):=\prod_{i=1}^n\frac{1+h_iT}{1-h_iT}
=\sum_{j\geq0}q_j T^j.
\]

\begin{thm}[Generators and freeness of the supercenter]\label{thm:main}
For each positive odd \(j\), there is a unique conjugation-invariant (see Section~\ref{sec:integral-lifts}) even central element \(\widetilde q_j\in U_R\) with \(\HC_R(\widetilde q_j)=q_j\). Let \(\widehat q_j\) be its reduction along \(R\to\kk\). Then
\[
\Zsup(\U)=\Zp\bigl[\widehat q_j:1\leq j<np,\ j\text{ odd}\bigr].
\]
The supercenter is a purely even domain and a free \(\Zp\)-module of rank \(p^n\).
\end{thm}

\section{Preliminaries}\label{sec:preliminaries}

\begin{defn}[The queer Lie superalgebra]\label{defn:queer}
For matrices \(A,B\in\Mat_n(\kk)\), set
\[
E(A):=
\begin{pmatrix}
A&0\\
0&A
\end{pmatrix},
\qquad
F(B):=
\begin{pmatrix}
0&B\\
B&0
\end{pmatrix}.
\]
The \emph{queer Lie superalgebra} \(\q(n)\) is the subsuperalgebra of \(\gl(n|n)\) with even and odd parts
\[
\q(n)_{\barzero}=\{E(A)\mid A\in\Mat_n(\kk)\},
\qquad
\q(n)_{\barone}=\{F(B)\mid B\in\Mat_n(\kk)\},
\]
equipped with the supercommutator bracket. Letting \(E_{ij}\in\Mat_n(\kk)\) denote the elementary matrix with \(1\) in the \((i,j)\)-entry and \(0\) elsewhere, we write
\[
e_{ij}:=E(E_{ij}),\qquad \xi_{ij}:=F(E_{ij}),
\qquad
h_i:=e_{ii},\qquad H_i:=\xi_{ii}
\qquad (1\leq i,j\leq n).
\]
Then \(\{e_{ij},\xi_{ij}\mid 1\leq i,j\leq n\}\) is a homogeneous \(\kk\)-basis of \(\q(n)\), called the \emph{standard basis}.
\end{defn}

For any homogeneous element \(x\), we denote its parity by \(|x|\in\{0,1\}\). Direct matrix multiplication yields the supercommutation relations
\[
\begin{aligned}
[e_{ij},e_{rs}]&=\delta_{jr}e_{is}-\delta_{is}e_{rj},\\
[e_{ij},\xi_{rs}]&=\delta_{jr}\xi_{is}-\delta_{is}\xi_{rj},\\
[\xi_{ij},\xi_{rs}]&=\delta_{jr}e_{is}+\delta_{is}e_{rj}.
\end{aligned}
\]
In particular, \(\q(n)_{\barzero}\cong\gl_n(\kk)\), and under this identification \(\q(n)_{\barone}\) is isomorphic to the adjoint \(\gl_n(\kk)\)-module.

Consider the three subsuperalgebras
\[
\begin{aligned}
\mathfrak n^-&=\operatorname{span}_{\kk}\{e_{ij},\xi_{ij}\mid 1\leq j<i\leq n\},\\
\h&=\operatorname{span}_{\kk}\{h_i,H_i\mid 1\leq i\leq n\},\\
\mathfrak n^+&=\operatorname{span}_{\kk}\{e_{ij},\xi_{ij}\mid 1\leq i<j\leq n\},
\end{aligned}
\]
which yield the standard triangular decomposition \(\q(n)=\mathfrak n^-\oplus\h\oplus\mathfrak n^+\). Fix a total order on the standard basis of each summand and concatenate them so that \(\mathfrak n^-\prec\h\prec\mathfrak n^+\); denote the resulting ordered basis by \(v_1,\ldots,v_{2n^2}\), and fix this ordering. By the PBW theorem, the set of ordered monomials
\[
\left\{
v_1^{a_1}\cdots v_{2n^2}^{a_{2n^2}}
\;\middle|\;
a_s\in
\begin{cases}
\ZZ_{\geq0},&|v_s|=0,\\
\{0,1\},&|v_s|=1
\end{cases}
\quad(1\leq s\leq 2n^2)
\right\}
\]
forms a \(\kk\)-basis of \(\U\), called the \emph{PBW basis}. Since the corresponding PBW bases of \(U(\mathfrak n^-)\), \(U(\h)\), and \(U(\mathfrak n^+)\) are subsets of the PBW basis above, the natural homomorphisms
\[
U(\mathfrak n^-)\longrightarrow\U,\qquad
U(\h)\longrightarrow\U,\qquad
U(\mathfrak n^+)\longrightarrow\U
\]
are injective. Note that in \(U(\h)\), the elements \(h_1,\ldots,h_n\) pairwise commute and are algebraically independent, whereas \(H_1,\ldots,H_n\) satisfy \(H_i^2=h_i\) and \(H_iH_j=-H_jH_i\) (\(i\neq j\)).

The monomials with a nonempty \(\mathfrak n^-\)-part or \(\mathfrak n^+\)-part span \(\mathfrak n^-\U+\U\mathfrak n^+\), yielding the direct sum decomposition
\[
\U=U(\h)\oplus\bigl(\mathfrak n^-\U+\U\mathfrak n^+\bigr).
\]
We define the (unshifted) \emph{Harish--Chandra projection} \(\HC\colon\U\to U(\h)\) to be the \(\kk\)-linear projection onto \(U(\h)\) along this direct sum; note that it preserves parity, fixes \(1\), and is a \(U(\h)\)-bimodule homomorphism.

For \(\epsilon\in\{0,1\}\), the \(\bar\epsilon\)-homogeneous component of the \emph{supercenter} \(\Zsup(\U)\) is
\[
\Zsup(\U)_{\bar\epsilon}
:=
\left\{
z\in\U_{\bar\epsilon}
\;\middle|\;
za=(-1)^{\epsilon|a|}az
\text{ for every homogeneous }a\in\U
\right\},
\]
so that \(\Zsup(\U)=\Zsup(\U)_{\barzero}\oplus\Zsup(\U)_{\barone}\).

Under the identification \(\q(n)_{\barzero}\cong\gl_n(\kk)\), the even part carries the restricted \(p\)-map \(E(A)^{[p]}=E(A^p)\) (\(A\in\Mat_n(\kk)\)). For any even element \(x\in\q(n)_{\barzero}\), since \(\operatorname{ad}(x^p)=(\operatorname{ad}x)^p=\operatorname{ad}(x^{[p]})\) on \(\q(n)\), the difference \(x^p-x^{[p]}\) lies in \(\Zsup(\U)_{\barzero}\) (see \cite[Section~1]{Yao2014}). For \(1\leq i,j\leq n\), set
\[
Z_{ij}:=e_{ij}^p-e_{ij}^{[p]}=
\begin{cases}
h_i^p-h_i, & i=j,\\
e_{ij}^p, & i\neq j,
\end{cases}
\qquad
Y:=(Z_{ij})_{1\leq i,j\leq n},
\]
and define the \emph{\(p\)-center} of \(\U\) to be the even central subalgebra
\[
\Zp:=\kk\bigl[x^p-x^{[p]}:x\in\q(n)_{\barzero}\bigr]\subseteq\Zsup(\U)_{\barzero}.
\]

\begin{prop}[The \(p\)-center and restricted PBW basis]\label{prop:restricted-pbw}
The \(p\)-center \(\Zp\) is the polynomial ring \(\kk[Z_{ij}:1\leq i,j\leq n]\) generated by the \(n^2\) algebraically independent elements \(Z_{ij}\). Moreover, for the fixed order \(v_1,\ldots,v_{2n^2}\) above, the set
\[
\left\{
v_1^{a_1}\cdots v_{2n^2}^{a_{2n^2}}
\;\middle|\;
a_s\in
\begin{cases}
\{0,\ldots,p-1\}, & |v_s|=0,\\
\{0,1\}, & |v_s|=1
\end{cases}
\quad (1\leq s\leq 2n^2)
\right\}
\]
forms a \(\Zp\)-basis of \(\U\), called the restricted PBW basis. In particular, \(\U\) is a free \(\Zp\)-module of rank \(p^{n^2}2^{n^2}\).
\end{prop}

\begin{proof}
For the even-before-odd ordering, see \cite[Proposition~2.2]{WZ09}. Swapping adjacent basis elements changes a PBW monomial only by a sign \(\pm 1\) plus terms of strictly smaller PBW degree, and using \(e_{ij}^p=Z_{ij}+e_{ij}^{[p]}\) over \(\Zp\) further lowers the degree so that every \(e_{ij}\) has exponent strictly less than \(p\). Ordering the basis by increasing total PBW degree, the transition matrix between the two sets of restricted PBW monomials is triangular with diagonal entries \(\pm 1\) (hence invertible over \(\Zp\), forming a change of basis); therefore the restricted PBW monomials in the fixed order \(v_1,\ldots,v_{2n^2}\) also form a \(\Zp\)-basis of \(\U\).
\end{proof}

Introduce the index set of the restricted PBW basis
\[
\mathcal I:=
\left\{
\alpha=(a_1,\ldots,a_{2n^2})\in\ZZ_{\geq0}^{2n^2}
\;\middle|\;
\begin{array}{ll}
a_s<p,& |v_s|=0,\\
a_s\leq1,& |v_s|=1
\end{array}
\quad(1\leq s\leq2n^2)
\right\},
\qquad
b_\alpha:=v_1^{a_1}\cdots v_{2n^2}^{a_{2n^2}},
\]
together with its parity subsets
\[
\mathcal I_{\bar\epsilon}:=
\left\{
\alpha\in\mathcal I
\;\middle|\;
\sum_{s=1}^{2n^2}a_s|v_s|\equiv\epsilon\pmod 2
\right\},
\qquad
m:=|\mathcal I_{\barzero}|=|\mathcal I_{\barone}|=p^{n^2}2^{n^2-1},
\]
each ordered lexicographically. Since \(\Zp\) is purely even, Proposition~\ref{prop:restricted-pbw} gives the direct sum decompositions
\[
\U=\bigoplus_{\alpha\in\mathcal I}\Zp b_\alpha,
\qquad
\U_{\bar\epsilon}=\bigoplus_{\alpha\in\mathcal I_{\bar\epsilon}}\Zp b_\alpha.
\]

Let \(K:=\Frac(\Zp)\). For any \(\Zp\)-module \(M\), write \(M_K:=(\Zp\setminus\{0\})^{-1}M\) for its localization; in particular, \(U_K=(\Zp\setminus\{0\})^{-1}\U\simeq\U\otimes_{\Zp}K\). Since \(\U\) is a free \(\Zp\)-module, the natural map \(\U\to U_K\), \(u\mapsto u/1\), is injective; we henceforth identify \(\U\) with its image in \(U_K\) and retain the notation \(b_\alpha\) and \(v_s\). Localizing the free decomposition above yields
\[
U_K=\bigoplus_{\alpha\in\mathcal I}Kb_\alpha,
\qquad
(U_K)_{\bar\epsilon}=\bigoplus_{\alpha\in\mathcal I_{\bar\epsilon}}Kb_\alpha,
\]
so \(\dim_K(U_K)_{\bar\epsilon}=m\). Since localization is exact, the inclusion \(\Zsup(\U)\hookrightarrow\U\) canonically identifies \(\Zsup(\U)_K\) with the \(K\)-subspace \(\{z/s\mid z\in\Zsup(\U),\ 0\ne s\in\Zp\}\subseteq\Zsup(U_K)\). Conversely, for any \(x/s\in U_K\) (with \(x\in\U\), \(0\ne s\in\Zp\)), we have \([v_i,x/s]=[v_i,x]/s\), which vanishes for all \(v_i\) if and only if \([v_i,x]=0\) in \(\U\) for all \(v_i\); hence \(x/s\in\Zsup(U_K)\) if and only if \(x\in\Zsup(\U)\). Consequently, \(\U\cap\Zsup(U_K)=\Zsup(\U)\), and we obtain a canonical isomorphism
\begin{equation}
\Zsup(\U)_K\xrightarrow{\ \sim\ }\Zsup(U_K),
\qquad z/s\longmapsto z/s
\quad\bigl(z\in\Zsup(\U),\ s\in\Zp\setminus\{0\}\bigr).
\label{eq:supercenter-fraction-field}
\end{equation}

We use Wang--Zhao's semisimplicity criterion for reduced enveloping algebras
\cite{WZ11} to bound \(\dim_K\Zsup(U_K)\). Ren, Shu, Yang, and Zhang study
these algebras in connection with the first super Kac--Weisfeiler conjecture
for the strange series \cite{RenShuYangZhang2023}. For a \(p\)-character
\(\chi\in\q(n)_{\barzero}^*\), define
\[
\U_\chi(\q(n))
:=
U(\q(n))
\Big/
\left\langle
x^p-x^{[p]}-\chi(x)^p:x\in\q(n)_{\barzero}
\right\rangle.
\]
By the reduced PBW theorem (see \cite[Proposition~2.4]{WZ09}), the images \(\bar b_\alpha\) of \(\{b_\alpha\mid\alpha\in\mathcal I\}\) form a \(\kk\)-basis of \(\U_\chi(\q(n))\), so
\[
\U_\chi(\q(n))=\bigoplus_{\alpha\in\mathcal I}\kk\bar b_\alpha,
\qquad
\U_\chi(\q(n))_{\bar\epsilon}=\bigoplus_{\alpha\in\mathcal I_{\bar\epsilon}}\kk\bar b_\alpha,
\]
and \(\dim_\kk(\U_\chi(\q(n)))_{\bar\epsilon}=m\).

\begin{prop}[Rank bound and module properties of the supercenter]
\label{prop:supercenter-basic}
The following statements hold:
\begin{enumerate}
\item The supercenter \(\Zsup(U_K)\) is purely even, and under the identification \eqref{eq:supercenter-fraction-field},
\[
\dim_K\Zsup(\U)_K=\dim_K\Zsup(U_K)\leq p^n.
\]
\item The supercenter \(\Zsup(\U)\) is purely even and is a finitely generated torsion-free \(\Zp\)-module.
\end{enumerate}
In particular, \(\Zsup(U(\q(1)))=\kk[h_1]\), which is free over \(\Zp=\kk[h_1^p-h_1]\) with basis \(1,h_1,\ldots,h_1^{p-1}\).
\end{prop}

\begin{proof}
We first treat the case \(n=1\), setting \(h:=h_1\) and \(H:=H_1\). Clearly \(U(\q(1))=\kk[h]\oplus H\kk[h]\), and the even summand \(\kk[h]\) is central. For \(g\in\kk[h]\), the supercommutator of \(H\) with \(Hg\) is \(2hg\), which vanishes only when \(g=0\). Thus \(\Zsup(U(\q(1)))=\kk[h]\). Setting \(t:=h^p-h\), we have \(\Zp=\kk[t]\), and the relation \(h^p=h+t\) shows that \(1,h,\ldots,h^{p-1}\) span \(\kk[h]\) over \(\kk[t]\). Moreover, in any relation \(\sum_{j=0}^{p-1}a_jh^j=0\) (\(a_j\in\kk[t]\)), each nonzero term \(a_jh^j\) has \(h\)-degree \(p\deg_t a_j+j\); since these degrees are pairwise distinct modulo \(p\), every \(a_j\) must vanish. This establishes the basis assertion for \(n=1\).

Since \(\kk\) is infinite, we may choose a diagonal \(p\)-character \(\chi\in\q(n)_{\barzero}^*\) with \(\chi(e_{ij})=0\) for \(i\ne j\) and
\[
\chi(h_i)\ne 0,\qquad \chi(h_i)\ne\pm\chi(h_j)\qquad (i\ne j).
\]
Such a character is semisimple in the sense of \cite[Section~2.2]{WZ11}. By \cite[Theorem~3.10]{WZ11}, \(\U_\chi(\q(n))\) is semisimple and decomposes into \(p^n\) unital graded-simple blocks. We claim that every graded-simple block \(B\) has supercenter \(\kk\cdot 1\). Indeed, any odd supercentral element \(z\in B\) satisfies \(z^2=0\), so \(Bz\) is a graded two-sided ideal of square zero, forcing \(z=0\) by graded simplicity; similarly, for any nonzero even central element \(a\in B\), graded simplicity gives \(Ba=B\), so \(a\) is invertible with even central inverse, making \(\Zsup(B)=\Zsup(B)_{\barzero}\) a finite field extension of the algebraically closed field \(\kk\), hence equal to \(\kk\cdot 1\). Since the supercenter of a direct sum is the direct sum of the supercenters of its blocks, we obtain
\[
\Zsup(\U_\chi(\q(n)))_{\barone}=0,
\qquad
\dim_\kk\Zsup(\U_\chi(\q(n)))_{\barzero}=p^n.
\]

For a fixed \(\epsilon\in\{0,1\}\), define the \(\Zp\)-linear supercommutator map
\[
\varphi_{\bar\epsilon}\colon\U_{\bar\epsilon}\longrightarrow\U^{\oplus 2n^2},
\qquad
u\longmapsto\bigl([v_1,u],[v_2,u],\ldots,[v_{2n^2},u]\bigr).
\]
With respect to the restricted PBW \(\Zp\)-basis \(\{b_\alpha\}_{\alpha\in\mathcal I_{\bar\epsilon}}\) of \(\U_{\bar\epsilon}\) (of size \(m\)) and the corresponding restricted PBW \(\Zp\)-basis of \(\U^{\oplus 2n^2}\), let \(D_{\bar\epsilon}\) be the matrix of \(\varphi_{\bar\epsilon}\); its entries lie in \(\Zp\). Localizing \(\varphi_{\bar\epsilon}\) at \(\Zp\setminus\{0\}\) gives the \(K\)-linear map
\[
(\varphi_{\bar\epsilon})_K\colon(U_K)_{\bar\epsilon}\longrightarrow U_K^{\oplus 2n^2},
\qquad
u\longmapsto\bigl([v_1,u],\ldots,[v_{2n^2},u]\bigr),
\]
whose matrix in the localized basis is again \(D_{\bar\epsilon}\) (viewed over \(K\)) and whose kernel is \(\Zsup(U_K)_{\bar\epsilon}\). On the other hand, we similarly define the \(\kk\)-linear map
\[
\bar\varphi_{\bar\epsilon,\chi}\colon\U_\chi(\q(n))_{\bar\epsilon}\longrightarrow\U_\chi(\q(n))^{\oplus 2n^2},
\qquad
\bar u\longmapsto\bigl([\bar v_1,\bar u],\ldots,[\bar v_{2n^2},\bar u]\bigr),
\]
whose kernel is \(\Zsup(\U_\chi(\q(n)))_{\bar\epsilon}\) and whose matrix in the reduced PBW basis \(\{\bar b_\alpha\}\) is \(D_{\bar\epsilon}(\chi)\), obtained from \(D_{\bar\epsilon}\) by substituting \(Z_{ij}=\chi(e_{ij})^p\). Any minor of \(D_{\bar\epsilon}(\chi)\) nonzero in \(\kk\) corresponds to a minor of \(D_{\bar\epsilon}\) nonzero in \(\Zp\), hence \(\rank_K D_{\bar\epsilon}\geq\rank_\kk D_{\bar\epsilon}(\chi)\). Applying rank--nullity to \((\varphi_{\bar\epsilon})_K\) and \(\bar\varphi_{\bar\epsilon,\chi}\) gives
\[
\dim_K\Zsup(U_K)_{\bar\epsilon}
=\dim_K\ker(\varphi_{\bar\epsilon})_K
=m-\rank_K D_{\bar\epsilon}
\leq m-\rank_\kk D_{\bar\epsilon}(\chi)
=\dim_\kk\Zsup(\U_\chi(\q(n)))_{\bar\epsilon}.
\]
Thus \(\dim_K\Zsup(U_K)_{\barzero}\leq p^n\) and \(\Zsup(U_K)_{\barone}=0\), proving \textup{(1)}.

Finally, by the parity-preserving embedding \(\U\hookrightarrow U_K\) and \(\U\cap\Zsup(U_K)=\Zsup(\U)\), we have \(\Zsup(\U)_{\barone}\subseteq\Zsup(U_K)_{\barone}=0\), so \(\Zsup(\U)\) is purely even and embeds as a \(\Zp\)-submodule of the finite-rank free \(\Zp\)-module \(\U_{\barzero}\). Since \(\Zp\) is a Noetherian domain, \(\Zsup(\U)\) is finitely generated and torsion-free over \(\Zp\), proving \textup{(2)}.
\end{proof}

\section{Integral lifts of \texorpdfstring{\(q_j\)}{q\_j}}\label{sec:integral-lifts}

Taking matrix entries in
\[
R:=\ZZ_{(p)}=\{a/b\in\QQ\mid a,b\in\ZZ,\ p\nmid b\}
\]
in Definition~\ref{defn:queer} yields the \(R\)-form of \(\q(n)\) and its universal enveloping algebra:
\[
\q(n)_R:=
\left\{
\begin{pmatrix}A&B\\B&A\end{pmatrix}
\;\middle|\;
A,B\in\Mat_n(R)
\right\},
\qquad
U_R:=U(\q(n)_R).
\]
We retain the notation above, using a subscript \(R\) for the corresponding objects over \(R\). The natural reduction homomorphism \(R\to\kk\), \(a/b\mapsto\overline a\,\overline b^{-1}\), has image the prime field \(\FF_p\subseteq\kk\) and kernel \(pR\). For \(d\geq 0\), let \(F_dU_R\) (and likewise \(F_d\U\)) denote the submodule spanned by the PBW monomials of total degree \(\sum_{s=1}^{2n^2}a_s\leq d\).

\begin{lem}[Harish--Chandra projection over \(R\)]
\label{lem:hc-over-R}
Set \(C_R:=U(\h_R)\) and \(J_R:=\mathfrak n^-_RU_R+U_R\mathfrak n^+_R\) inside \(U_R\).
\begin{enumerate}
\item As above, in the fixed order the PBW monomials with nonnegative even exponents and odd exponents in \(\{0,1\}\) form an \(R\)-basis of \(U_R\), and we have the direct sum decomposition
\[
U_R=C_R\oplus J_R.
\]
The resulting Harish--Chandra projection \(\HC_R\colon U_R\to C_R\) preserves parity, fixes \(1\), and is a \(C_R\)-bimodule homomorphism.

\item Let \(w_R\) (resp.\ \(w\)) denote the same monic PBW monomial in \(U_R\) (resp.\ \(\U\)). Define
\[
\operatorname{red}_U(cw_R):=\overline c\,w \qquad (c\in R)
\]
along \(R\to\FF_p\subseteq\kk\) and extend linearly to \(\operatorname{red}_U\colon U_R\to\U\). Then \(\operatorname{red}_U\) is an algebra homomorphism with \(\ker\operatorname{red}_U=pU_R\), compatible with the Harish--Chandra projection: \(\HC(\operatorname{red}_U(u))=\operatorname{red}_U(\HC_R(u))\) for all \(u\in U_R\).

\item If \(z,w\) are even supercentral elements of \(U_R\) (resp.\ \(\U\)), then \(\HC_R(z)\) (resp.\ \(\HC(z)\)) lies in the even supercenter of \(U(\h_R)\) (resp.\ \(U(\h)\)) and satisfies
\[
\HC_R(zw)=\HC_R(z)\HC_R(w)
\qquad
\bigl(\text{resp.\ }\HC(zw)=\HC(z)\HC(w)\bigr).
\]
In particular, \(\HC_R\) (resp.\ \(\HC\)) restricts to a unital algebra homomorphism on the even part of the supercenter.
\end{enumerate}
\end{lem}

\begin{proof}
The standard basis still forms an \(R\)-basis of \(\q(n)_R\) and \(2\in R^\times\), so by \cite[Proposition~3.4 and Lemma~A.4]{MasuokaShibata2017} the PBW theorem holds over \(R\) for any fixed order on the basis. Since \([\h_R,\mathfrak n^\pm_R]\subseteq\mathfrak n^\pm_R\), \(J_R\) is a \(C_R\)-bimodule, proving \textup{(1)}.

For \textup{(2)}, \(\operatorname{red}_U\) is an algebra homomorphism by the universal property of the universal enveloping algebra. By the PBW theorem, a PBW expansion maps to zero if and only if every coefficient lies in \(\ker(R\to\kk)=pR\), giving \(\ker\operatorname{red}_U=pU_R\). Compatibility with the Harish--Chandra projection is immediate from the definitions of \(\HC_R\), \(\HC\), and \(\operatorname{red}_U\).

For \textup{(3)}, we treat \(U_R\) (the argument for \(\U\) is identical). For any \(a\in C_R\), the \(C_R\)-bimodule property gives \(a\HC_R(z)=\HC_R(az)=\HC_R(za)=\HC_R(z)a\), so \(\HC_R(z)\) lies in the even supercenter of \(C_R\). One readily checks that \(J_Rw\subseteq J_R\), whence
\[
zw-\HC_R(z)\HC_R(w)=\HC_R(z)\bigl(w-\HC_R(w)\bigr)+\bigl(z-\HC_R(z)\bigr)w\in J_R,
\]
and applying \(\HC_R\) yields \(\HC_R(zw)=\HC_R(z)\HC_R(w)\).
\end{proof}

When the coefficient ring is clear from context, we write \(\HC\) for the corresponding Harish--Chandra projection.

\begin{setup}[Conjugation invariance]\label{setup:conjugation-invariance}
Let \(\mathbf T=(t_{ij})_{1\leq i,j\leq n}\) be an \(n\times n\) matrix of even indeterminates. Matrix conjugation \(E(A)\mapsto E(\mathbf T A\mathbf T^{-1})\), \(F(B)\mapsto F(\mathbf T B\mathbf T^{-1})\) preserves Lie superbrackets, and hence the formulas on the standard basis
\[
\mathcal C_{\mathbf T}(e_{ij})=\sum_{a,b}t_{ai}(\mathbf T^{-1})_{jb}e_{ab},
\qquad
\mathcal C_{\mathbf T}(\xi_{ij})=\sum_{a,b}t_{ai}(\mathbf T^{-1})_{jb}\xi_{ab}
\]
induce an \(R\)-algebra homomorphism \(\mathcal C_{\mathbf T}\colon U_R\to U_R[t_{ij}:1\leq i,j\leq n][\det(\mathbf T)^{-1}]\). An element \(z\in U_R\) is called \emph{conjugation-invariant} if \(\mathcal C_{\mathbf T}(z)=z\); let \(\mathscr Z_R^{\,G}\) be the \(R\)-subalgebra of all conjugation-invariant even supercentral elements of \(U_R\). Over \(\kk\) one similarly defines \(\mathcal C_{\mathbf T}\colon\U\to\U[t_{ij}:1\leq i,j\leq n][\det(\mathbf T)^{-1}]\) and the \(\kk\)-subalgebra \(\mathscr Z_\kk^{\,G}\). Specializing \(\mathbf T\mapsto g\in\GL_n(\kk)\) recovers the conjugation automorphism \(\operatorname{Ad}_g\); clearly, for elements of \(U_R\), parity, supercentrality, and conjugation invariance are preserved under the reduction map.
\end{setup}

\begin{lem}[Conjugation-invariant \(\HC\) injectivity]
\label{lem:conjugation-invariant-hc}
The Harish--Chandra projection restricts to an injection
\[
\HC|_{\mathscr Z_\kk^{\,G}}\colon\mathscr Z_\kk^{\,G}\longrightarrow U(\h),
\]
and preserves PBW degree: \(\deg_{\mathrm{PBW}}\HC(z)=\deg_{\mathrm{PBW}}z\) for every nonzero \(z\in\mathscr Z_\kk^{\,G}\).
\end{lem}

\begin{proof}
Work with the PBW basis in the fixed order and consider the associated graded algebra \(\operatorname{gr}\U=\bigoplus_{d\geq 0}F_d\U/F_{d-1}\U\) (with \(F_{-1}\U=0\)). Take any nonzero \(z\in\mathscr Z_\kk^{\,G}\) of PBW degree \(d\), let \(f\) be the top-degree part of its PBW expansion, and write \(\bar f:=f+F_{d-1}\U=z+F_{d-1}\U\ne 0\) for the coset of \(z\) in \(\operatorname{gr}_d\U=F_d\U/F_{d-1}\U\). Since \(\HC\) preserves the PBW filtration (i.e., \(\HC(F_d\U)\subseteq F_dU(\h)\)), it induces a linear map \(\operatorname{gr}\HC\colon\operatorname{gr}\U\to\operatorname{gr}U(\h)\) on each quotient. If \((\operatorname{gr}\HC)(\bar f)\ne 0\), then \(\HC(z)\notin F_{d-1}U(\h)\), which gives both \(\HC(z)\ne 0\) (injectivity) and \(\deg_{\mathrm{PBW}}\HC(z)=d=\deg_{\mathrm{PBW}}z\). Assume for contradiction that \((\operatorname{gr}\HC)(\bar f)=0\).

Recall that
\[
\operatorname{gr}\U=P\otimes_\kk\bigwedge_\kk(y_{ij}:1\leq i,j\leq n),
\qquad
P:=\kk[x_{ij}:1\leq i,j\leq n],
\]
where the variables \(x_{ij}:=e_{ij}+F_0\U\) and \(y_{ij}:=\xi_{ij}+F_0\U\) have degree \(1\). Because all Lie superbracket terms arising from reordering factors fall into lower filtration degrees, \(\operatorname{gr}\HC\) is precisely the algebra homomorphism sending all off-diagonal variables \(x_{ij},y_{ij}\) (\(i\ne j\)) to \(0\) and fixing the diagonal variables \(x_{ii},y_{ii}\). Matrix conjugation \(\mathcal C_{\mathbf T}\) is itself an algebra homomorphism mapping each standard basis element to a linear combination of standard basis elements, so it preserves the PBW filtration and induces an algebra homomorphism on \(\operatorname{gr}\U\) given by the same matrix formulas:
\[
(\operatorname{gr}\mathcal C_{\mathbf T})(x_{ij})=\sum_{a,b}t_{ai}(\mathbf T^{-1})_{jb}x_{ab},
\qquad
(\operatorname{gr}\mathcal C_{\mathbf T})(y_{ij})=\sum_{a,b}t_{ai}(\mathbf T^{-1})_{jb}y_{ab}.
\]
Reducing \(\mathcal C_{\mathbf T}(z)=z\) modulo \(F_{d-1}\U\) yields \((\operatorname{gr}\mathcal C_{\mathbf T})(\bar f)=\bar f\). Likewise, for any homogeneous element \(a\in\q(n)\), the super Leibniz rule shows that \(\operatorname{ad}(a)\) also preserves the PBW filtration and induces a graded derivation \(\operatorname{gr}(\operatorname{ad}(a))\) on \(\operatorname{gr}\U\) obeying the super Leibniz rule; reducing \(\operatorname{ad}(a)(z)=0\) modulo \(F_{d-1}\U\) yields \(\operatorname{gr}(\operatorname{ad}(a))(\bar f)=0\).

\noindent\textbf{Step 1: Showing that the exterior-degree-zero component \(f_0\) of \(\bar f\) vanishes.}
Decompose \(\bar f\) by the number of odd variables \(y_{ij}\) as \(\bar f=\sum_{m=0}^{n^2}f_m\), where \(f_m\in P\otimes_\kk\bigwedge_\kk^m(y_{ij})\); in particular, \(f_0\in P\). Since the conjugation action \(\operatorname{gr}\mathcal C_{\mathbf T}\) preserves the number of \(y_{ij}\), we have
\[
(\operatorname{gr}\mathcal C_{\mathbf T})(f_m)=f_m
\qquad (m=0,1,\ldots,n^2).
\]
In particular, specializing the indeterminate matrix \(\mathbf T\) to any invertible matrix \(g\in\GL_n(\kk)\) yields
\[
(\operatorname{gr}\operatorname{Ad}_g)(f_0)=f_0
\qquad (\forall\,g\in\GL_n(\kk)).
\]

Moreover, since \((\operatorname{gr}\HC)(\bar f)=\sum_{m=0}^{n^2}(\operatorname{gr}\HC)(f_m)=0\) and \((\operatorname{gr}\HC)(f_m)\in\kk[x_{11},\ldots,x_{nn}]\otimes_\kk\bigwedge_\kk^m(y_{ii})\), it follows that \((\operatorname{gr}\HC)(f_0)=0\); that is, \(f_0\) vanishes identically when all off-diagonal \(x_{ij}\) are set to \(0\).

Identify \(P\) with the ring of polynomial functions on \(\Mat_n(\kk)\) via \(x_{ij}(M):=M_{ji}=\operatorname{tr}(E_{ij}M)\). For any \(g\in\GL_n(\kk)\) and \(M\in\Mat_n(\kk)\), matrix multiplication gives \(gE_{ij}g^{-1}=\sum_{a,b}g_{ai}(g^{-1})_{jb}E_{ab}\), and hence
\[
\bigl((\operatorname{gr}\operatorname{Ad}_g)(x_{ij})\bigr)(M)
=\sum_{a,b}g_{ai}(g^{-1})_{jb}\operatorname{tr}(E_{ab}M)
=\operatorname{tr}\!\bigl(gE_{ij}g^{-1}M\bigr)
=\operatorname{tr}\!\bigl(E_{ij}g^{-1}Mg\bigr)
=x_{ij}(g^{-1}Mg).
\]
Since \(\operatorname{gr}\operatorname{Ad}_g\) is an algebra homomorphism and \(f_0\in P\) is a polynomial in the \(x_{ij}\), we also have \(\bigl((\operatorname{gr}\operatorname{Ad}_g)(f_0)\bigr)(M)=f_0(g^{-1}Mg)\); combined with \((\operatorname{gr}\operatorname{Ad}_g)(f_0)=f_0\), this gives
\[
f_0(g^{-1}Mg)=f_0(M)
\qquad (\forall\,g\in\GL_n(\kk),\ M\in\Mat_n(\kk)).
\]

On the other hand, for any diagonal matrix \(D=\diag(\lambda_1,\ldots,\lambda_n)\), we have \(x_{ij}(D)=0\) for all \(i\ne j\); since \(f_0\) vanishes when all off-diagonal \(x_{ij}\) are set to \(0\), it follows that \(f_0(D)=0\) for every diagonal matrix \(D\).

When \(n=1\), there are no off-diagonal variables, so \(f_0=0\) immediately. When \(n\geq 2\), consider the discriminant \(\Delta\) of the characteristic polynomial \(\chi_M(t)=\det(tI_n-M)\) of \(M\); as a polynomial in the coefficients of \(\chi_M(t)\), and hence in the entries of \(M\), we may view \(\Delta\in P\). Since \(\kk\) is infinite, we can choose \(n\) distinct elements \(\lambda_1,\ldots,\lambda_n\in\kk\); the diagonal matrix \(D=\diag(\lambda_1,\ldots,\lambda_n)\) satisfies \(\Delta(D)=\prod_{1\leq i<j\leq n}(\lambda_i-\lambda_j)^2\ne 0\), so \(\Delta\ne 0\). For any \(M\in\Mat_n(\kk)\) with \(\Delta(M)\ne 0\), \(\chi_M(t)\) has no repeated roots over the algebraically closed field \(\kk\), so \(M\) has \(n\) distinct eigenvalues and is therefore diagonalizable. Choosing \(g\in\GL_n(\kk)\) so that \(g^{-1}Mg=\Lambda\) is diagonal, we obtain
\[
f_0(M)=f_0(g^{-1}Mg)=f_0(\Lambda)=0.
\]
Hence, whether \(\Delta(M)=0\) or \(\Delta(M)\ne 0\), we have \((\Delta f_0)(M)=\Delta(M)f_0(M)=0\) for all \(M\in\Mat_n(\kk)\). Since \(\kk\) is an infinite field, a polynomial vanishing everywhere on \(\Mat_n(\kk)\cong\kk^{n^2}\) must be the zero polynomial, so \(\Delta f_0=0\in P\). Because the polynomial ring \(P\) is an integral domain and \(\Delta\ne 0\), we conclude that \(f_0=0\).

\noindent\textbf{Step 2: Showing \(\bar f=0\) to obtain a contradiction.}
Let \(D_{ab}:=\operatorname{gr}(\operatorname{ad}(\xi_{ab}))\) be the graded derivation of \(\operatorname{gr}\U\) induced by \(\operatorname{ad}(\xi_{ab})\). The supercommutation relations directly give
\[
D_{ab}(x_{ij})=\delta_{bi}y_{aj}-\delta_{aj}y_{ib},
\qquad
D_{ab}(y_{ij})=\delta_{bi}x_{aj}+\delta_{aj}x_{ib}.
\]
For any \(v\in P\) and \(w\in\bigwedge_\kk(y_{ij})\), since \(v\) is even, the super Leibniz rule gives
\[
D_{ab}(v\cdot w)=D_{ab}(v)\cdot w+v\cdot D_{ab}(w),
\]
where the first term raises the number of odd variables by \(1\) and the second lowers it by \(1\). Accordingly, split \(D_{ab}=D^+_{ab}+D^-_{ab}\) into its raising and lowering parts by extending linearly from
\[
D^+_{ab}(v\cdot w):=D_{ab}(v)\cdot w,
\qquad
D^-_{ab}(v\cdot w):=v\cdot D_{ab}(w),
\]
so that \(D^+_{ab}\) annihilates \(\bigwedge_\kk(y_{ij})\) and \(D^-_{ab}\) annihilates \(P\).

Further, for each pair of indices \((i,j)\), define a \(P\)-linear operator \(\partial_{y_{ij}}\colon\operatorname{gr}\U\to\operatorname{gr}\U\) as follows: for any ordered exterior monomial \(w=y_{\alpha_1}\cdots y_{\alpha_m}\), set \(\partial_{y_{ij}}(w):=0\) if \(w\) does not contain \(y_{ij}\), and if its \(r\)-th factor is \(y_{\alpha_r}=y_{ij}\), set
\[
\partial_{y_{ij}}(y_{\alpha_1}\cdots y_{\alpha_m})
:=(-1)^{r-1}\,y_{\alpha_1}\cdots\widehat{y_{\alpha_r}}\cdots y_{\alpha_m},
\]
where \(\widehat{y_{\alpha_r}}\) indicates omission of that variable. Since \(D_{ab}\) is an odd derivation, applying the super Leibniz rule factor by factor to \(w\) yields
\[
D^-_{ab}=\sum_{i,j}D_{ab}(y_{ij})\,\partial_{y_{ij}}
=\sum_{i,j}(\delta_{bi}x_{aj}+\delta_{aj}x_{ib})\,\partial_{y_{ij}}.
\]

Let \(\rho_0\colon\operatorname{gr}\U\to P\) be the algebra homomorphism sending all \(y_{ij}\) to \(0\) (i.e., taking \(f_0\)). We claim that \(\rho_0\) restricts to an injection on the common kernel \(\bigcap_{a,b}\ker D_{ab}\). Indeed, suppose a nonzero element \(\bar r=\sum_s r_s\in\bigcap_{a,b}\ker D_{ab}\) satisfies \(\rho_0(\bar r)=r_0=0\), and choose the least \(t\geq 1\) with \(r_t\ne 0\) (setting \(r_{-1}=0\)). Extracting the component of \(D_{ab}(\bar r)=0\) with \(t-1\) odd variables gives
\[
D^-_{ab}(r_t)+D^+_{ab}(r_{t-2})=0.
\]
By the minimality of \(t\) and \(r_0=0\), we have \(r_{t-2}=0\), leaving the homogeneous linear system
\[
\sum_{i,j}(\delta_{bi}x_{aj}+\delta_{aj}x_{ib})\partial_{y_{ij}}r_t=0
\qquad (1\leq a,b\leq n).
\]
Viewing this as a linear system in the \(n^2\) unknowns \(\partial_{y_{ij}}r_t\), its coefficient matrix \(C\) (with rows indexed by \((a,b)\) and columns by \((i,j)\)) has entries in \(P\). Substituting the identity matrix \(x_{ij}=\delta_{ij}\) gives \(C_{(a,b),(i,j)}=2\delta_{bi}\delta_{aj}\), which is twice the permutation matrix \((a,b)\mapsto(b,a)\) and hence has determinant \(\pm 2^{n^2}\ne 0\) (since \(p>2\)). Therefore \(\det C\in P\) is nonzero, \(C\) is invertible over \(\Frac(P)\), and consequently every \(\partial_{y_{ij}}r_t=0\).

However, for any \(t\geq 1\), every nonzero exterior monomial in \(r_t\) contains at least one \(y_{ij}\), and \(\partial_{y_{ij}}\) maps distinct ordered exterior monomials containing \(y_{ij}\) to distinct exterior monomials up to a sign \(\pm 1\); hence \(\partial_{y_{ij}}r_t=0\) for all \(i,j\) forces all coefficients of \(r_t\) in \(P\) to vanish, contradicting \(r_t\ne 0\).

Combining \(\rho_0(\bar f)=f_0=0\) from Step~1 with the injectivity in Step~2, together with \(\operatorname{gr}(\operatorname{ad}(a))(\bar f)=0\) (for every homogeneous element \(a\in\q(n)\)), which puts \(\bar f\in\bigcap_{a,b}\ker D_{ab}\), we obtain \(\bar f=0\), contradicting \(\bar f\ne 0\). Hence \((\operatorname{gr}\HC)(\bar f)\ne 0\), completing the proof.
\end{proof}

\begin{cor}[Domain property and additivity of PBW degree]
\label{cor:supercenter-domain-degree}
The supercenter \(\Zsup(\U)\) is a purely even commutative integral domain, and for any nonzero \(z,w\in\Zsup(\U)\),
\[
\deg_{\mathrm{PBW}}(zw)=\deg_{\mathrm{PBW}}(z)+\deg_{\mathrm{PBW}}(w).
\]
\end{cor}

\begin{proof}
By Proposition~\ref{prop:supercenter-basic}, \(\Zsup(\U)\) is purely even, hence commutative. Given nonzero elements \(z,w\in\Zsup(\U)\), let \(\bar f,\bar g\in\operatorname{gr}\U\) be the images of their top-degree PBW parts in \(\operatorname{gr}\U\); both lie in the common kernel of the graded derivations \(D_{ab}\) from the proof of Lemma~\ref{lem:conjugation-invariant-hc}. Since \(\rho_0\colon\operatorname{gr}\U\to P\) is injective on this common kernel, we have \(\rho_0(\bar f)\ne 0\) and \(\rho_0(\bar g)\ne 0\). Because \(P\) is an integral domain, \(\rho_0(\bar f\bar g)=\rho_0(\bar f)\rho_0(\bar g)\ne 0\), so \(\bar f\bar g\ne 0\). Setting \(d:=\deg_{\mathrm{PBW}}z+\deg_{\mathrm{PBW}}w\), the image of \(zw\) in \(F_d\U/F_{d-1}\U\) is \(\bar f\bar g\ne 0\), which gives \(zw\ne 0\) and \(\deg_{\mathrm{PBW}}(zw)=d\).
\end{proof}

\begin{rem}[Pointwise test for conjugation invariance]
\label{rem:pointwise-conjugation-test}
Over the infinite field \(\kk\), an element \(z\in\U\) is conjugation-invariant (Setup~\ref{setup:conjugation-invariance}) if and only if \(\operatorname{Ad}_g(z)=z\) for all \(g\in\GL_n(\kk)\). Necessity is clear. Conversely, multiplying each PBW coefficient of \(\mathcal C_{\mathbf T}(z)-z\) by a sufficiently high power of \(\det(\mathbf T)\) clears denominators and produces a polynomial \(q(\mathbf T)\) vanishing identically on \(\GL_n(\kk)\); then \(\det(\mathbf T)q(\mathbf T)\) vanishes on all of \(\Mat_n(\kk)\), so \(\det(\mathbf T)q(\mathbf T)=0\) since \(\kk\) is infinite, and the domain property gives \(q(\mathbf T)=0\), whence \(\mathcal C_{\mathbf T}(z)=z\).
\end{rem}

To pass between characteristic zero and \(R=\ZZ_{(p)}\), note that \(R[1/p]=\QQ\) and set
\[
U_{\QQ}:=U_R[1/p]\simeq U(\q(n)_{\QQ}),
\qquad
C_{\QQ}:=C_R[1/p]\simeq U(\h_{\QQ}).
\]
We have natural embeddings \(U_R\hookrightarrow U_{\QQ}\) and \(C_R\hookrightarrow C_{\QQ}\), compatible with the projection \(\HC_{\QQ}\colon U_{\QQ}\to C_{\QQ}\). Write \(F_dU_{\QQ}\) for the span of PBW monomials of total degree at most \(d\), define \(\mathcal C_{\mathbf T}\) on \(U_{\QQ}\) by the same formulas as in Setup~\ref{setup:conjugation-invariance}, and write \(\mathscr Z_{\QQ}^{\,G}\subseteq U_{\QQ}\) for the \(\QQ\)-subalgebra of conjugation-invariant even supercentral elements of \(U_{\QQ}\). In characteristic \(p\), \(\HC\) is no longer injective on the full supercenter \(\Zsup(\U)\) (for instance, every off-diagonal \(p\)-central element \(Z_{ij}\) with \(i\ne j\) lies in its kernel); restricting to the conjugation-invariant even supercenter \(\mathscr Z_\kk^{\,G}\) restores injectivity, allowing \(p\)-integrality of characteristic-zero lifts to be detected solely from their Harish--Chandra images.

\begin{thm}[\(\HC\) injectivity and \(p\)-integrality criterion]
\label{thm:hc-injectivity-p-integrality}
The Harish--Chandra projection restricts on \(\mathscr Z_R^{\,G}\) and \(\mathscr Z_{\QQ}^{\,G}\) to injective unital algebra homomorphisms
\[
\HC_R|_{\mathscr Z_R^{\,G}}\colon\mathscr Z_R^{\,G}\longrightarrow C_R,
\qquad
\HC_{\QQ}|_{\mathscr Z_{\QQ}^{\,G}}\colon\mathscr Z_{\QQ}^{\,G}\longrightarrow C_{\QQ}.
\]
Moreover, inside \(U_{\QQ}\),
\[
\bigl\{z\in\mathscr Z_{\QQ}^{\,G}\mid\HC_{\QQ}(z)\in C_R\bigr\}=\mathscr Z_R^{\,G}.
\]
In other words, a characteristic-zero element \(z\in\mathscr Z_{\QQ}^{\,G}\) is \(p\)-integral (all of its PBW coefficients lie in \(R=\ZZ_{(p)}\), with denominators not divisible by \(p\)) if and only if its Harish--Chandra image \(\HC_{\QQ}(z)\) lies in \(C_R\).
\end{thm}

\begin{proof}
By Lemma~\ref{lem:hc-over-R}\textup{(3)}, \(\HC_R|_{\mathscr Z_R^{\,G}}\) is a unital \(R\)-algebra homomorphism, and similarly \(\HC_{\QQ}|_{\mathscr Z_{\QQ}^{\,G}}\) is a unital \(\QQ\)-algebra homomorphism. From the common PBW basis we immediately have \(\mathscr Z_{\QQ}^{\,G}\cap U_R=\mathscr Z_R^{\,G}\).

Write any nonzero rational number \(c\in\QQ^\times\) uniquely as \(c=p^m\frac{a}{b}\) with \(m\in\ZZ\), \(a,b\in\ZZ\), \(b>0\), \(\gcd(a,b)=1\), and \(p\nmid a\), \(p\nmid b\), and define its \(p\)-adic valuation by \(v_p(c):=m\); then \(c\in R\) if and only if \(v_p(c)\geq 0\), and \(c\in R^\times\) if and only if \(v_p(c)=0\). For any nonzero element \(u\) of \(U_{\QQ}\) or \(C_{\QQ}\), let \(v_p(u)\in\ZZ\) denote the minimum \(p\)-adic valuation of its nonzero PBW coefficients, so that \(u\in U_R\) (resp.\ \(C_R\)) if and only if \(v_p(u)\geq 0\).

Take any nonzero \(z\in\mathscr Z_{\QQ}^{\,G}\) and set \(r:=v_p(z)\) and \(X:=p^{-r}z\). Then \(X\in\mathscr Z_R^{\,G}\) has at least one PBW coefficient of \(p\)-adic valuation \(0\) (i.e., a unit in \(R\)), so its reduction \(\overline X:=\operatorname{red}_U(X)\in\U\) is nonzero and lies in \(\mathscr Z_\kk^{\,G}\) by Setup~\ref{setup:conjugation-invariance}. Lemma~\ref{lem:conjugation-invariant-hc} yields \(\HC(\overline X)\ne 0\), and compatibility with reduction (Lemma~\ref{lem:hc-over-R}\textup{(2)}) implies that \(\HC_R(X)\) also has a unit PBW coefficient. Consequently,
\[
\HC_{\QQ}(z)=p^r\HC_R(X)\ne 0,
\qquad
v_p\bigl(\HC_{\QQ}(z)\bigr)=r.
\]
This immediately proves injectivity of \(\HC_{\QQ}\) on \(\mathscr Z_{\QQ}^{\,G}\), and hence injectivity of \(\HC_R\) on \(\mathscr Z_R^{\,G}\) since \(\HC_R=\HC_{\QQ}|_{U_R}\). For nonzero \(z\in\mathscr Z_{\QQ}^{\,G}\), we have \(\HC_{\QQ}(z)\in C_R\) if and only if \(r=v_p(\HC_{\QQ}(z))\geq 0\), i.e., \(z\in U_R\), which is equivalent to \(z\in\mathscr Z_R^{\,G}\) because \(\mathscr Z_{\QQ}^{\,G}\cap U_R=\mathscr Z_R^{\,G}\). The case \(z=0\) is trivial.
\end{proof}

The matrix recursion for Sergeev's odd-indexed cyclic elements in characteristic zero is given in \cite[(4.1)--(4.2)]{PoletaevaSerganova2016}, and their central characters are computed in \cite[Sections~2.2--2.3]{GN2019}. Brundan, Comes, and Kujawa construct even central elements in characteristic different from \(2\) and relate them to Sergeev's elements by the antipode \cite[Theorem~4.5 and Proposition~4.6]{BCK2019}. See \cite[Proposition~1.1]{NazarovSergeev2006} for the characteristic-zero generation result and \cite{LuoWang2025,DasPattanayak2025} for constructions from tensor invariants.

Expanding \(Q_n(T)\) from Section~\ref{sec:introduction} as a formal power series in \(T\) gives
\[
q_j=\sum_{\substack{a_1,\ldots,a_n\geq 0\\a_1+\cdots+a_n=j}}
2^{|\{i\mid a_i>0\}|}h_1^{a_1}\cdots h_n^{a_n}
\qquad (j\geq 0),
\]
so each \(q_j\) is a homogeneous symmetric polynomial of degree \(j\) with integer coefficients. Moreover, for any distinct indices \(i,l\), substituting \(h_i=t\) and \(h_l=-t\) into \(Q_n(T)\) cancels the corresponding pair of factors:
\[
\frac{1+tT}{1-tT}\cdot\frac{1-tT}{1+tT}=1,
\]
so the resulting expression for \(q_j\) is independent of \(t\) and equals the result of setting \(h_i=h_l=0\), which is precisely the opposite-pair cancellation property noted in the introduction. In classical symmetric function theory, \(q_j\) is the one-row Schur \(Q\)-polynomial (see \cite[Chapter~III, Section~8]{Macdonald1995}).

\begin{prop}[Integral lifts of \(q_j\)]
\label{prop:integral-q-lifts}
For each positive odd integer \(j\), there exists a unique element \(\widetilde q_j\in\mathscr Z_R^{\,G}\) such that
\[
\HC_R(\widetilde q_j)=q_j,
\qquad
\deg_{\mathrm{PBW}}(\widetilde q_j)=j.
\]
In particular, when \(n=1\), \(\widetilde q_j=2h_1^j\).
\end{prop}

\begin{proof}
Set \(z_0:=1\); we construct \(z_j\in\mathscr Z_R^{\,G}\) with \(\HC_R(z_j)=q_j\) for all integers \(j\geq 1\), and set \(\widetilde q_j:=z_j\) for odd \(j\). When \(n=1\), \(q_j=2h_1^j\) and \(\HC_R\) is the identity on the even part \(R[h_1]\), so \(z_j=2h_1^j\).

Assume now that \(n\geq 2\). Extend scalars of \(U_{\QQ}\) from \(\QQ\) to \(\mathbb C\) to obtain \(U_{\mathbb C}\) and its unshifted Harish--Chandra projection \(\HC_{\mathbb C}\). We first show that \(\HC_{\mathbb C}(z)\in\mathbb C[h_1,\ldots,h_n]\) for every even central element \(z\in U_{\mathbb C}\). Since \(\HC_{\mathbb C}\) is a parity-preserving \(C_{\mathbb C}\)-bimodule homomorphism, \(\HC_{\mathbb C}(z)\) is even and commutes with every \(H_l\); by the PBW theorem it expands uniquely as
\[
\HC_{\mathbb C}(z)=\sum_{\substack{I\subseteq\{1,\ldots,n\}\\|I|\text{ even}}} f_I H_I,
\qquad
f_I\in\mathbb C[h_1,\ldots,h_n],
\]
where \(H_I:=H_{i_1}\cdots H_{i_{2r}}\) for \(I=\{i_1<\cdots<i_{2r}\}\) (with \(H_\varnothing:=1\)). Using \([H_l,h_i]=0\), \(H_lH_i=-H_iH_l\) (\(i\ne l\)), and \(H_l^2=h_l\), a direct calculation for any \(1\leq l\leq n\) gives \([H_l,H_I]=0\) when \(l\notin I\) and \([H_l,H_I]=\pm\,2h_lH_{I\setminus\{l\}}\) when \(l\in I\). Hence
\[
0=\bigl[H_l,\HC_{\mathbb C}(z)\bigr]
=\sum_{\substack{I\ni l\\|I|\text{ even}}}\pm\,2h_lf_I\,H_{I\setminus\{l\}}.
\]
As \(I\) ranges over the even-sized subsets containing \(l\), the sets \(I\setminus\{l\}\) are pairwise distinct, so \(2h_lf_I=0\) and hence \(f_I=0\) for every such \(I\). Since \(l\) is arbitrary, \(f_I=0\) for every nonempty even-sized subset \(I\), yielding \(\HC_{\mathbb C}(z)=f_\varnothing\in\mathbb C[h_1,\ldots,h_n]\).

Since \(q_j\) is symmetric and \(q_j(t,-t,h_3,\ldots,h_n)\) is independent of \(t\), Gorelik's description of the unshifted Harish--Chandra image \cite[Sections~3.3.2 and~3.5, Theorem~13.1]{Gorelik2006QShapovalov} gives a unique even central element \(z_j\in U_{\mathbb C}\) with \(\HC_{\mathbb C}(z_j)=q_j\); moreover, its PBW degree equals the degree of its Harish--Chandra image \cite[Theorem~12.2.1 and Corollary~12.2.2]{Gorelik2006QShapovalov}, so \(z_j\in F_jU_{\mathbb C}\).

We next show that \(z_j\) actually lies in the rational space \(F_jU_{\QQ}\). Set \(V_{\QQ}:=(F_jU_{\QQ})_{\barzero}\) and \(D:=\dim_{\QQ}V_{\QQ}\), so that \(V_{\mathbb C}:=(F_jU_{\mathbb C})_{\barzero}=V_{\QQ}\otimes_{\QQ}\mathbb C\) has the same set of even PBW monomials as a \(\mathbb C\)-basis. Because \(\operatorname{ad}(e_{ab})\), \(\operatorname{ad}(\xi_{ab})\) (\(1\leq a,b\leq n\)), and \(\HC_{\mathbb C}\) all have rational matrix entries in the PBW basis, and \(q_j\in\ZZ[h_1,\ldots,h_n]\subseteq F_jC_{\QQ}\) has rational coefficients, the conditions
\[
[e_{ab},z]=0,\qquad [\xi_{ab},z]=0\quad(1\leq a,b\leq n),\qquad \HC_{\mathbb C}(z)=q_j
\]
for an unknown \(z\in V_{\mathbb C}\) are equivalent in the fixed PBW basis to a rational inhomogeneous linear system \(A\mathbf c=\mathbf b\) in the \(D\) PBW coefficients \(\mathbf c\in\mathbb C^D\) of \(z\).

Since the \(e_{ab}\) and \(\xi_{ab}\) generate \(U_{\mathbb C}\), the elements \(z\in V_{\mathbb C}\) satisfying these conditions are precisely the even central elements with \(\HC_{\mathbb C}(z)=q_j\); by the previous paragraph, \(z_j\in V_{\mathbb C}\) is the unique solution in \(\mathbb C^D\). Thus \(\rank(A)=\rank(A\mid\mathbf b)=D\), and since the system has rational coefficients it also has a unique solution in \(\QQ^D\). Hence all PBW coefficients of \(z_j\) are rational, i.e., \(z_j\in (F_jU_{\QQ})_{\barzero}\subseteq F_jU_{\QQ}\).

To verify conjugation invariance, work over the rational function field \(L:=\QQ(t_{ab}:1\leq a,b\leq n)\) and consider the linear path \(G(s):=I_n+s(\mathbf T-I_n)\) over \(L(s)\), with \(M:=G(s)^{-1}G'(s)\). For any constant matrix \(A\), formal differentiation of \(GAG^{-1}\) gives \(G[M,A]G^{-1}\); applying this to the generators \(e_{ab},\xi_{ab}\) and using that \(z_j\) is even and central yields
\[
\frac{d}{ds}\operatorname{Ad}_{G(s)}(z_j)=\operatorname{Ad}_{G(s)}\bigl([E(M),z_j]\bigr)=0.
\]
Hence every PBW coefficient of \(\operatorname{Ad}_{G(s)}(z_j)\) is a rational function of \(s\) with vanishing derivative, and is therefore constant in characteristic zero. Since \(\det G(0)=1\) and \(\det G(1)=\det(\mathbf T)\) are both nonzero, evaluating at \(s=0\) and \(s=1\) gives \(\mathcal C_{\mathbf T}(z_j)=z_j\) over \(L\), and therefore \(z_j\in\mathscr Z_{\QQ}^{\,G}\) via \(\QQ[t_{ab}:1\leq a,b\leq n][\det(\mathbf T)^{-1}]\hookrightarrow L\).

Finally, since \(q_j\in\ZZ[h_1,\ldots,h_n]\subseteq C_R\), Theorem~\ref{thm:hc-injectivity-p-integrality} gives \(z_j\in\mathscr Z_R^{\,G}\) together with its uniqueness. From \(U_R\cap F_jU_{\QQ}=F_jU_R\), filtration preservation of \(\HC_R\), and \(\deg_{\mathrm{PBW}}(q_j)=j\), we conclude that \(\deg_{\mathrm{PBW}}(z_j)=j\).
\end{proof}

For any \(n\geq 1\), the scalar matrix \(E(I_n)=\sum_{i=1}^n h_i\) is even, central, and conjugation-invariant, and \(2E(I_n)\) has Harish--Chandra image \(q_1\); uniqueness therefore gives \(\widetilde q_1=2\sum_{i=1}^n h_i\).

\begin{rem}[Relation to Capelli series and the queer super Yangian]
Over \(\mathbb C\), the series \(L(x):=\sum_{j\geq 0}z_j x^{-j}\) formed from the elements \(z_j\) in the proof above coincides with the shifted normalized one-row Capelli series \(\mathcal D_n(x-1)\): each reciprocal falling factorial of order \(r\) in \(\mathcal D_n(x-1)\) has leading term \(x^{-r}\), so every coefficient is a finite sum, and substituting \(u=x-1\) into \cite[(2.13)--(2.14)]{DasPattanayak2026} gives
\[
\HC_{\mathbb C}\bigl(\mathcal D_n(x-1)\bigr)
=\prod_{i=1}^n\frac{x+h_i}{x-h_i}
=Q_n(x^{-1})=\HC_{\mathbb C}(L(x)),
\]
whence \(\mathcal D_n(x-1)=L(x)\) term by term by injectivity of \(\HC_{\mathbb C}\) on the supercenter of \(U_{\mathbb C}\) \cite[Theorem~13.1]{Gorelik2006QShapovalov}. Here the coefficient of the reciprocal falling factorial of order \(r\) in \(\mathcal D_n(u)\) is the normalized Capelli element \(C_{(r)}/r!\), whose Harish--Chandra image is given by the one-row case of \cite[Remark~5.4 and~(5.5)]{KashubaMolev2025}; moreover, in characteristic zero, mapping the central series of the queer super Yangian into the principal finite \(W\)-algebra and then applying the Harish--Chandra projection yields the same product \(Q_n(x^{-1})\) \cite[Proposition~3.1 and~(3.4)]{ChangHu2026} (see also \cite{ChangWang2025} for an expression in terms of Gauss generators).
\end{rem}

\begin{defn}[The algebra of reduced generators]
\label{defn:reduced-cancellation-algebra}
For each positive odd integer \(j\), take \(\widetilde q_j\in\mathscr Z_R^{\,G}\subseteq U_R\) from Proposition~\ref{prop:integral-q-lifts}, apply the reduction map to obtain
\[
\widehat q_j:=\operatorname{red}_U(\widetilde q_j)\in\U,
\]
and define the subalgebras
\[
C_q:=\kk[\widehat q_j:j\geq 1\text{ odd}],
\qquad
\Pq:=\Zp[\widehat q_j:j\geq 1\text{ odd}]\subseteq\U.
\]
\end{defn}

By Lemma~\ref{lem:hc-over-R}\textup{(2)} and Setup~\ref{setup:conjugation-invariance}, every \(\widehat q_j\) remains even, supercentral, and conjugation-invariant, so \(C_q\subseteq\mathscr Z_\kk^{\,G}\); since \(\Zp\subseteq\Zsup(\U)_{\barzero}\), we also have \(\Pq\subseteq\Zsup(\U)_{\barzero}\). Moreover, each \(\widehat q_j\) satisfies
\[
\HC(\widehat q_j)=\overline q_j,
\]
where \(\overline q_j=\operatorname{red}_U(q_j)\in\kk[h_1,\ldots,h_n]\) is the image of the integer polynomial \(q_j\) under the reduction map.

\section{Generators of the cancellation ring}\label{sec:cancellation}

Throughout Sections~\ref{sec:cancellation}--\ref{sec:conductor-lifts}, we assume \(n\geq 2\).

\begin{prop}
\label{prop:cancellation-generators}
Following the opposite-pair cancellation ring of symmetric polynomials described in the introduction, define the cancellation ring over \(\kk\) by
\[
\Gamma:=
\bigl\{f\in\kk[h_1,\ldots,h_n]\text{ symmetric}\;\big|\;
 f(t,-t,h_3,\ldots,h_n)=f(0,0,h_3,\ldots,h_n)\bigr\},
\]
where \(t\) is an indeterminate. Then the reductions \(\overline P_\lambda\) of the Schur \(P\)-polynomials indexed by strict partitions of length at most \(n\) form a \(\kk\)-basis of \(\Gamma\), and
\[
\Gamma=\kk[\overline q_j:j\geq 1\text{ odd}].
\]
\end{prop}

\begin{proof}
We give a direct proof using the Pfaffian formula and the monic leading-term property of Schur \(P\)-polynomials in lexicographic order (see also \cite[Theorem~2.11(Q)]{Pragacz1991} for a characterization of the cancellation ring in finitely many variables, and \cite[Section~4.7]{NakagawaNaruse2016} for the Schur \(P\)-polynomial basis indexed by strict partitions).

A \emph{partition} is a finite sequence of nonnegative integers \(\lambda=(\lambda_1\geq\lambda_2\geq\cdots\geq\lambda_m)\) (identified up to appending trailing zeros); its nonzero entries are its parts, the number of parts is its length \(\ell(\lambda)\), and their sum is its size \(|\lambda|\). A partition whose parts are pairwise distinct is called \emph{strict}. For a strict partition \(\lambda\), define \(P_\lambda(h_1,\ldots,h_n):=1\) if \(\ell(\lambda)=0\) (the empty partition), \(P_\lambda(h_1,\ldots,h_n):=0\) if \(\ell(\lambda)>n\), and for \(1\leq m:=\ell(\lambda)\leq n\) with \(\lambda=(\lambda_1>\cdots>\lambda_m>0)\), define the \emph{Schur \(P\)-polynomial} \cite[Chapter~III, Section~8, p.~253]{Macdonald1995} by
\[
P_\lambda(h_1,\ldots,h_n)
:=\sum_{(j_1,\ldots,j_m)}
h_{j_1}^{\lambda_1}\cdots h_{j_m}^{\lambda_m}
\prod_{1\leq a<b\leq m}\frac{h_{j_a}+h_{j_b}}{h_{j_a}-h_{j_b}}
\prod_{a=1}^m\prod_{i\notin\{j_1,\ldots,j_m\}}\frac{h_{j_a}+h_i}{h_{j_a}-h_i},
\]
where \((j_1,\ldots,j_m)\) ranges over all ordered \(m\)-tuples of distinct indices in \(\{1,\ldots,n\}\). This polynomial \(P_\lambda(h_1,\ldots,h_n)\) is homogeneous of degree \(|\lambda|\), symmetric, and has integer coefficients.

For \(a>b\geq 0\), set
\[
q_{a,b}:=q_aq_b+2\sum_{i=1}^b(-1)^iq_{a+i}q_{b-i}.
\]
For a strict partition \(\lambda\) with \(1\leq m\leq n\) as above, set \(2r:=m\) if \(m\) is even, and append \(\lambda_{m+1}:=0\) with \(2r:=m+1\) if \(m\) is odd. Form the \(2r\times 2r\) skew-symmetric matrix \(M_\lambda\) with zero diagonal and upper-triangular entries \(q_{\lambda_i,\lambda_j}\) for \(1\leq i<j\leq 2r\) (in particular, \(q_{\lambda_i,0}=q_{\lambda_i}\)). By the Pfaffian formula for the Schur \(Q\)-polynomial \(Q_\lambda:=2^{\ell(\lambda)}P_\lambda\) \cite[Section~1, p.~135, and Section~2, p.~142]{Pragacz1991} (see also \cite[Theorem~4.1]{Okada2019}),
\[
Q_\lambda=\operatorname{Pf}(M_\lambda)=2^{\ell(\lambda)}P_\lambda\in\ZZ[q_1,q_2,\ldots],
\]
where \(\operatorname{Pf}(M_\lambda)\) is the Pfaffian of the skew-symmetric matrix \(M_\lambda\) (an integer polynomial in its entries). Since \(p>2\), this gives \(P_\lambda\in R[q_1,q_2,\ldots]\). Reducing along \(R\to\kk\) and setting \(\overline P_\lambda:=\operatorname{red}_U(P_\lambda)\in\kk[h_1,\ldots,h_n]\), we obtain \(\overline P_\lambda\in\kk[\overline q_1,\overline q_2,\ldots]\). Moreover, every \(\overline q_j\), and hence \(\overline P_\lambda\), clearly belongs to \(\Gamma\) (for the empty partition, \(\overline P_\varnothing=1\) trivially satisfies the same properties).

For a partition \(\mu\), let \(m_\mu(h_1,\ldots,h_n)\) denote the corresponding \emph{monomial symmetric polynomial}: when \(\ell(\mu)\leq n\), pad \(\mu\) with trailing zeros to an \(n\)-tuple \((\mu_1,\ldots,\mu_n)\) and define \(m_\mu(h_1,\ldots,h_n):=\sum_\alpha h_1^{\alpha_1}\cdots h_n^{\alpha_n}\), where \(\alpha=(\alpha_1,\ldots,\alpha_n)\) ranges over all distinct permutations of \((\mu_1,\ldots,\mu_n)\) (writing \(h^\alpha:=h_1^{\alpha_1}\cdots h_n^{\alpha_n}\)); when \(\ell(\mu)>n\), set \(m_\mu(h_1,\ldots,h_n):=0\). By the monomial expansion of Schur \(P\)-polynomials \cite[Chapter~III, Section~8, p.~253 and~(8.7)]{Macdonald1995}, for every strict partition \(\lambda\) of length at most \(n\) we have
\[
P_\lambda(h_1,\ldots,h_n)
=m_\lambda(h_1,\ldots,h_n)
+\sum_{\mu\lhd\lambda}a_{\lambda,\mu}m_\mu(h_1,\ldots,h_n),
\qquad a_{\lambda,\mu}\in\ZZ,
\]
where \(\mu\lhd\lambda\) means that \(\lambda\) strictly dominates \(\mu\), i.e., \(|\mu|=|\lambda|\), \(\mu\ne\lambda\), and after padding both partitions with trailing zeros to align them, \(\sum_{i=1}^s\mu_i\leq\sum_{i=1}^s\lambda_i\) for all \(s\geq 1\). It follows immediately that in lexicographic order \(h_1>\cdots>h_n\), the leading term of \(P_\lambda\) is \(h^\lambda\), and this monic leading-term property is preserved upon reduction along \(R\to\kk\) to \(\overline P_\lambda\).

We first establish a coefficient formula upon substituting \((t,-t,h_3,\ldots,h_n)\) for an arbitrary homogeneous symmetric polynomial (which will also be used in Section~\ref{sec:cartan-basis}). Let \(f\in\kk[h_1,\ldots,h_n]\) be a homogeneous symmetric polynomial with leading term \(ch^\lambda\) (\(c\ne 0\)) in lexicographic order \(h_1>\cdots>h_n\). By symmetry, \(\lambda=(\lambda_1\geq\cdots\geq\lambda_n\geq 0)\) is a partition. Suppose a positive integer \(a\) occurs at least twice in \(\lambda\); deleting two occurrences of \(a\) and denoting the remaining entries by \(\sigma_3,\ldots,\sigma_n\), symmetry implies that \(h_1^ah_2^a\prod_{i=3}^n h_i^{\sigma_i}\) has coefficient \(c\) in \(f\). Consider the coefficient of \(t^{2a}\prod_{i=3}^n h_i^{\sigma_i}\) in \(f(t,-t,h_3,\ldots,h_n)\): any contributing monomial must be of the form \(h_1^\beta h_2^\gamma\prod_{i=3}^n h_i^{\sigma_i}\) with \(\beta+\gamma=2a\). When \(\beta=\gamma=a\), this monomial is unique and contributes \((-1)^ac\). When \(\beta\ne\gamma\), set \(b:=\max(\beta,\gamma)>a\); rearranging \((\beta,\gamma,\sigma_3,\ldots,\sigma_n)\) in decreasing order yields a tuple strictly larger than \(\lambda\) (the decreasing rearrangement of \((a,a,\sigma_3,\ldots,\sigma_n)\)) in lexicographic order, so its coefficient in \(f\) vanishes by symmetry and the maximality of \(\lambda\). Hence
\begin{equation}
\left[t^{2a}\prod_{i=3}^n h_i^{\sigma_i}\right]
f(t,-t,h_3,\ldots,h_n)=(-1)^a c\ne 0.
\label{eq:repeated-leading-coefficient}
\end{equation}

We now show that the polynomials \(\overline P_\lambda\) indexed by strict partitions of length at most \(n\) form a \(\kk\)-basis of \(\Gamma\). Let \(f\in\Gamma\) be a homogeneous polynomial of degree \(d\) with leading term \(ch^\lambda\) (\(c\ne 0\)) in lexicographic order \(h_1>\cdots>h_n\). Then \(\lambda\) must be strict: otherwise, if \(\lambda\) has a repeated positive part \(a\), then \eqref{eq:repeated-leading-coefficient} gives a nonzero \(t^{2a}\)-coefficient in \(f(t,-t,h_3,\ldots,h_n)\), contradicting the cancellation condition \(f(t,-t,h_3,\ldots,h_n)=f(0,0,h_3,\ldots,h_n)\). Since \(\overline P_\lambda\in\Gamma\) has leading term \(h^\lambda\), the difference \(f-c\overline P_\lambda\) still lies in \(\Gamma\) and either vanishes or has leading term strictly smaller than \(h^\lambda\) in lexicographic order. As there are only finitely many partitions of size \(d\) and length at most \(n\), induction on lexicographic order shows that the degree-\(d\) homogeneous part of \(\Gamma\) is spanned by the \(\overline P_\lambda\) with \(|\lambda|=d\) and \(\ell(\lambda)\leq n\). Moreover, \(\Gamma\) is the direct sum of its homogeneous components, and the polynomials \(\overline P_\lambda\) for distinct strict partitions \(\lambda\) have distinct leading terms \(h^\lambda\) and are hence \(\kk\)-linearly independent; thus
\[
\Gamma=\bigoplus_{\substack{\lambda\text{ strict}\\\ell(\lambda)\leq n}}\kk\overline P_\lambda.
\]

Combining this with \(\overline P_\lambda\in\kk[\overline q_1,\overline q_2,\ldots]\subseteq\Gamma\) immediately gives \(\Gamma=\kk[\overline q_1,\overline q_2,\ldots]\). Reducing the identity \(Q_n(T)Q_n(-T)=1\) to \(\kk[h_1,\ldots,h_n][\![T]\!]\) and extracting the coefficient of \(T^{2b}\) (\(b\geq 1\)) yields
\[
2\overline q_{2b}+\sum_{j=1}^{2b-1}(-1)^j\overline q_j\overline q_{2b-j}=0.
\]
Since \(2\) is invertible in \(\kk\), this relation expresses each \(\overline q_{2b}\) as a \(\kk\)-polynomial in \(\overline q_1,\ldots,\overline q_{2b-1}\). By induction on \(b\geq 1\), every even-indexed \(\overline q_{2b}\) lies in \(\kk[\overline q_j:j\geq 1\text{ odd}]\), and hence
\[
\Gamma=\kk[\overline q_j:j\geq 1\text{ odd}].
\]
\end{proof}

\section{Free basis of the difference-cancellation ring}\label{sec:cartan-basis}

For \(0\leq i\leq n\), let \(e_i:=e_i(h_1,\ldots,h_n)\in\kk[h_1,\ldots,h_n]\) denote the \(i\)-th elementary symmetric polynomial in \(h_1,\ldots,h_n\) (with \(e_0:=1\)). By the fundamental theorem of symmetric polynomials \cite[Chapter~I, Section~2, (2.4), pp.~20--21]{Macdonald1995}, the ring of symmetric polynomials in \(h_1,\ldots,h_n\) is \(B:=\kk[e_1,\ldots,e_n]\). Set
\[
u_i:=h_i^p-h_i,
\qquad
a_j:=e_j(u_1,\ldots,u_n),
\qquad
A:=\kk[a_1,\ldots,a_n]\subseteq B,
\]
where \(u_i\) is the diagonal \(p\)-central element \(Z_{ii}\) from Section~\ref{sec:preliminaries}.
From this section onward, we abbreviate the reduced polynomials \(\overline q_j\in\kk[h_1,\ldots,h_n]\) to \(q_j\), so that in \(\kk[h_1,\ldots,h_n][\![T]\!]\) we have
\[
Q_n(T)=\prod_{i=1}^n\frac{1+h_iT}{1-h_iT}=\sum_{j\geq 0}q_jT^j.
\]
By Proposition~\ref{prop:cancellation-generators}, \(\Gamma=\kk[q_j:j\geq 1\text{ odd}]\subseteq B\); set \(H:=A[\Gamma]\subseteq B\).

\begin{lem}[Freeness of \(B\) over \(A\)]
\label{lem:B-free-over-A}
The elements \(a_1,\ldots,a_n\) are algebraically independent over \(\kk\), and the ring \(B\) is a free \(A\)-module of rank \(p^n\), with a basis given by
\[
\bigl\{e_1^{r_1}\cdots e_n^{r_n}\mid 0\leq r_i<p\bigr\}.
\]
\end{lem}

\begin{proof}
In characteristic \(p\) we have \(e_j(h_1^p,\ldots,h_n^p)=e_j^p\), so expanding \(a_j=e_j(h_1^p-h_1,\ldots,h_n^p-h_n)\) gives
\begin{equation}
a_j=e_j^p+\text{terms of degree strictly less than }pj.
\label{eq:a-leading-term}
\end{equation}
Using multi-index notation, every \(\mathbf d\in\ZZ_{\geq 0}^n\) decomposes uniquely as \(\mathbf d=p\alpha+\mathbf r\) with \(\alpha,\mathbf r\in\ZZ_{\geq 0}^n\) and \(0\leq r_i<p\). By \eqref{eq:a-leading-term}, the top-degree homogeneous component of \(a^\alpha e^{\mathbf r}\) is precisely \(e^{p\alpha+\mathbf r}=e^{\mathbf d}\), and induction on degree shows that the products \(a^\alpha e^{\mathbf r}\) span \(B\) over \(\kk\). On the other hand, by the fundamental theorem of symmetric polynomials, \(e_1,\ldots,e_n\) are algebraically independent over \(\kk\), so the monomials \(e^{\mathbf d}\) are \(\kk\)-linearly independent; comparing top-degree homogeneous components shows that the products \(a^\alpha e^{\mathbf r}\) are also \(\kk\)-linearly independent, and hence \(\{a^\alpha e^{\mathbf r}\mid \alpha,\mathbf r\in\ZZ_{\geq 0}^n,\ 0\leq r_i<p\}\) forms a \(\kk\)-basis of \(B\).

In particular, setting \(\mathbf r=0\) shows that \(\{a^\alpha\mid \alpha\in\ZZ_{\geq 0}^n\}\) is \(\kk\)-linearly independent, so \(a_1,\ldots,a_n\) are algebraically independent over \(\kk\) and \(\{a^\alpha\}\) forms a \(\kk\)-basis of \(A=\kk[a_1,\ldots,a_n]\). Grouping the \(\kk\)-basis expansion of any element of \(B\) according to the \(p^n\) remainder vectors \(\mathbf r\) shows that every element of \(B\) can be written uniquely as \(\sum_{0\leq r_i<p} f_{\mathbf r}e^{\mathbf r}\) with \(f_{\mathbf r}\in A\), so \(\{e_1^{r_1}\cdots e_n^{r_n}\mid 0\leq r_i<p\}\) is a free \(A\)-basis of \(B\).
\end{proof}

Define the unital algebra homomorphism
\[
\rho\colon B\longrightarrow\kk[t,h_3,\ldots,h_n],
\qquad
f\longmapsto f(t,-t,h_3,\ldots,h_n),
\]
and the linear operator
\[
\nabla\colon B\longrightarrow\kk[t,h_3,\ldots,h_n],
\qquad
(\nabla f)(t,h_3,\ldots,h_n):=f(t+1,-t-1,h_3,\ldots,h_n)-f(t,-t,h_3,\ldots,h_n).
\]
We call \(\ker\nabla\) the \emph{difference-cancellation ring}, and set \(J_n:=\ker(\partial_t\circ\rho)\), where \(\partial_t\) denotes formal partial differentiation with respect to \(t\). Clearly \(J_n\) is a unital graded \(\kk\)-subalgebra of \(B\) with respect to total degree.

By definition, \(\ker\nabla\) is the unital \(\kk\)-subalgebra of \(B\) on which the two algebra homomorphisms \(f\mapsto f(t+1,-t-1,h_3,\ldots,h_n)\) and \(\rho\) agree. Since \(\rho(\Gamma)\) is independent of \(t\), we have \(\Gamma\subseteq\ker\nabla\); moreover, in characteristic \(p\), \((t+1)^p-(t+1)=t^p-t\) and \((-t-1)^p-(-t-1)=(-t)^p-(-t)\), so \(a_j\in\ker\nabla\), and hence \(H=A[\Gamma]\subseteq\ker\nabla\).
Note that \(\nabla f=\rho(f)(t+1,h_3,\ldots,h_n)-\rho(f)(t,h_3,\ldots,h_n)\). Since \((t+1)^a-t^a=at^{a-1}+\text{lower-degree terms}\) for every \(a\geq 1\), for any \(f\in B\) of total degree \(d\geq 1\) with top homogeneous component \(f_d\), the lower-degree components of \(f\) map under \(\nabla\) to degree at most \(d-2\), and hence the degree-\((d-1)\) homogeneous component of \(\nabla f\) is precisely \(\partial_t\rho(f_d)\). In particular, the top homogeneous component of any nonzero element of \(\ker\nabla\) lies in \(J_n\); below we use a homogeneous basis of \(J_n\) to prove \(H=\ker\nabla\) and construct a free \(A\)-basis of \(H\).

Set \(P_n:=\kk[e_1^p,\ldots,e_n^p]\). A partition is called \emph{\(p\)-strict} if every repeated positive part is divisible by \(p\) (note that the condition of being \(p\)-strict is weaker than being strict).

\begin{lem}[Leading terms in \(J_n\)]
\label{lem:differential-cancellation-reps}
With respect to lexicographic order \(h_1>\cdots>h_n\):
\begin{enumerate}
\item \(P_n[\Gamma]\subseteq J_n\), and the partition corresponding to the leading term of every nonzero homogeneous polynomial in \(J_n\) is \(p\)-strict.
\item For every \(p\)-strict partition \(\lambda\) of length at most \(n\), there exists a homogeneous polynomial
\[
F_\lambda\in P_n[q_j:1\leq j<np,\ j\text{ odd}]
\]
with leading term \(h^\lambda\) (padding \(\lambda\) with zeros to an \(n\)-tuple), expressible as a weighted-homogeneous polynomial of weight \(|\lambda|\) in the \(e_i^p\) (weight \(pi\)) and \(q_j\) (weight \(j\)), with \(F_0=1\) for the zero partition.
\end{enumerate}
\end{lem}

\begin{proof}
\textup{(1)} For any \(f\in\Gamma\), Proposition~\ref{prop:cancellation-generators} shows that \(\rho(f)\) is independent of \(t\), i.e., \(\partial_t\rho(f)=0\), so \(\Gamma\subseteq J_n\). Since \(\operatorname{char}\kk=p\), for each \(1\leq i\leq n\) we have
\[
\partial_t\rho(e_i^p)=\partial_t\bigl(\rho(e_i)^p\bigr)=p\,\rho(e_i)^{p-1}\partial_t\rho(e_i)=0,
\]
so \(e_i^p\in J_n\), and therefore \(P_n[\Gamma]\subseteq J_n\).

Let \(0\ne f\in J_n\) be a homogeneous polynomial of degree \(d\) with leading term \(ch^\lambda\) (\(c\ne 0\)). If a positive part \(a\) occurs at least twice in \(\lambda\), delete two occurrences and denote the remaining entries by \(\sigma_3,\ldots,\sigma_n\). Differentiating \eqref{eq:repeated-leading-coefficient} with respect to \(t\) gives
\[
\left[t^{2a-1}\prod_{i=3}^n h_i^{\sigma_i}\right]
\partial_t\rho(f)=2a(-1)^ac.
\]
Since \(\partial_t\rho(f)=0\) and \(2c\ne 0\), we get \(p\mid a\), so \(\lambda\) is \(p\)-strict.

\textup{(2)} Let \(\lambda\) be a \(p\)-strict partition of length at most \(n\) (for the zero partition we simply take \(F_0:=1\)). Extract the positive parts of \(\lambda\) not divisible by \(p\) as a strict partition \(\mathbf b=(b_1>\cdots>b_\ell>0)\), and divide the remaining positive parts by \(p\) to obtain a partition \(\eta\). Following the definition of Schur \(P\)-polynomials in Section~\ref{sec:cancellation}, let \(J=(j_1,\ldots,j_\ell)\) range over ordered \(\ell\)-tuples of distinct indices in \(\{1,\ldots,n\}\) (with \(J=\varnothing\) when \(\ell=0\)), set \(J^\complement:=\{1,\ldots,n\}\setminus\{j_1,\ldots,j_\ell\}\), use the multi-index notation \(h_J^{\mathbf c}:=\prod_{a=1}^\ell h_{j_a}^{c_a}\), and define
\[
K_J:=
\prod_{1\leq a<b\leq\ell}\frac{h_{j_a}+h_{j_b}}{h_{j_a}-h_{j_b}}
\prod_{a=1}^{\ell}\prod_{s\in J^\complement}\frac{h_{j_a}+h_s}{h_{j_a}-h_s},
\qquad
\widetilde F_\lambda:=\sum_J h_J^{\mathbf b}K_J\,m_\eta(h_s^p:s\in J^\complement)
\]
(with the convention that empty products and \(m_\varnothing\) equal \(1\)).

\noindent\textbf{Step 1: Proof that \(\widetilde F_\lambda\in P_n[\Gamma]\).}
By the fundamental theorem of symmetric polynomials, \(m_\eta(h_s^p:s\in J^\complement)\) can be written as a polynomial in the elementary symmetric polynomials of \(\{h_s^p\mid s\in J^\complement\}\) whose coefficients depend only on \(\eta\) and not on \(J\). In characteristic \(p\), the identity
\[
\prod_{s\in J^\complement}(1+h_s^p T)
=\left(\sum_{i=0}^n e_i^p T^i\right)\prod_{a=1}^\ell(1+h_{j_a}^p T)^{-1}
\]
holds in the formal power series ring. Expanding each factor \((1+h_{j_a}^p T)^{-1}=\sum_{m\geq 0}(-1)^m h_{j_a}^{pm}T^m\) on the right-hand side and comparing the coefficients of \(T^r\) for each \(0\leq r\leq n-\ell\) yields
\[
e_r(h_s^p:s\in J^\complement)
=\sum_{\substack{\mathbf m\in\ZZ_{\geq 0}^\ell\\ |\mathbf m|\leq r}}
(-1)^{|\mathbf m|} e_{r-|\mathbf m|}^p\, h_J^{p\mathbf m},
\]
where \(\mathbf m=(m_1,\ldots,m_\ell)\) and \(|\mathbf m|:=m_1+\cdots+m_\ell\). Since only finitely many \(\mathbf m\) satisfy \(|\mathbf m|\leq r\) for fixed \(r\), this is a finite sum, and each coefficient \((-1)^{|\mathbf m|}e_{r-|\mathbf m|}^p\in P_n\) is independent of \(J\). Substituting into \(m_\eta\) gives a finite expansion
\[
m_\eta(h_s^p:s\in J^\complement)=\sum_{\mathbf d} A_{\mathbf d} h_J^{p\mathbf d},
\qquad
A_{\mathbf d}\in P_n,
\]
with \(\mathbf d\in\ZZ_{\geq 0}^\ell\) and coefficients \(A_{\mathbf d}\) independent of \(J\). Hence \(\widetilde F_\lambda=\sum_{\mathbf d}A_{\mathbf d}M_{\mathbf b+p\mathbf d}\), where \(M_{\mathbf c}:=\sum_J h_J^{\mathbf c}K_J\). For every \(\mathbf c\in\ZZ_{\geq 0}^\ell\), \(M_{\mathbf c}\) is symmetric. Let \(V:=\prod_{1\leq i<j\leq n}(h_i-h_j)\) be the Vandermonde polynomial. Because each factor \(h_i-h_j\) appears at most once (up to sign) in the denominator of \(K_J\), the product \(f:=V M_{\mathbf c}\) clears all denominators and becomes a polynomial \(f\in\kk[h_1,\ldots,h_n]\). Since \(V\) is alternating and \(M_{\mathbf c}\) is symmetric, swapping any two variables \(h_i,h_j\) (\(i<j\)) negates \(f\), so \(f\) is also alternating. Setting \(h_i=h_j\) gives \(f|_{h_i=h_j}=-f|_{h_i=h_j}\), which with \(\operatorname{char}\kk=p>2\) forces \(f|_{h_i=h_j}=0\), hence \((h_i-h_j)\mid f\). Since the factors \(h_i-h_j\) (\(1\leq i<j\leq n\)) are pairwise coprime, their product \(V\) divides \(f=V M_{\mathbf c}\) in \(\kk[h_1,\ldots,h_n]\); thus \(M_{\mathbf c}\in\kk[h_1,\ldots,h_n]\) is a polynomial, and hence \(M_{\mathbf c}\in B\). Substituting \((t,-t,h_3,\ldots,h_n)\), all denominators of \(K_J\) are clearly nonzero; if \(1\in J\) or \(2\in J\), the numerator of \(K_J\) contains the factor \(t+(-t)=0\); if \(1,2\notin J\), then \(h_J^{\mathbf c}\) does not involve \(h_1,h_2\) and the factors of \(K_J\) for \(s=1,2\) are mutual reciprocals and cancel. Therefore \(M_{\mathbf c}\) satisfies the opposite-pair cancellation condition from the introduction, so \(M_{\mathbf c}\in\Gamma\) and consequently \(\widetilde F_\lambda\in P_n[\Gamma]\).

\noindent\textbf{Step 2: Leading term of \(\widetilde F_\lambda\) and construction of \(F_\lambda\).}
Let \(\delta_V:=(n-1,n-2,\ldots,0)\), so \(V\) has leading term \(h^{\delta_V}\). Up to sign, \(VK_J\) simply replaces the differences in \(V\) involving positions in \(J\) by the corresponding sums, keeping the leading variable of each linear factor unchanged, so \(VK_J\) has leading term \(\pm h^{\delta_V}\). Expanding \(m_\eta(h_s^p:s\in J^\complement)\) into distinct monomials and multiplying by \(h_J^{\mathbf b}\) produces exponent vectors \(\alpha\) that are permutations of \(\lambda\), giving maximal exponent \(\delta_V+\alpha\) upon multiplying by \(VK_J\). Since \(\alpha\leq_{\mathrm{lex}}\lambda\) with equality if and only if \(\alpha=\lambda\), there is a unique contribution to \(h^{\delta_V+\lambda}\): the distinct parts \(b_a\) not divisible by \(p\) uniquely determine their positions \(J=(j_1,\ldots,j_\ell)\) in \(\lambda\), and the remaining exponents uniquely specify one monomial of \(m_\eta\). Hence \(V\widetilde F_\lambda\) has leading term \(\pm h^{\delta_V+\lambda}\), and dividing by \(V\) shows that \(\widetilde F_\lambda\) has leading term \(\pm h^\lambda\). Choosing the appropriate sign and setting \(F_\lambda:=\pm\widetilde F_\lambda\in P_n[\Gamma]\), we obtain leading term \(h^\lambda\). Since \(K_J\) has degree \(0\), \(F_\lambda\) is homogeneous of degree \(\sum_a b_a+p|\eta|=|\lambda|\); keeping only the weight-\(|\lambda|\) part of the above \(P_n[\Gamma]\)-expression yields a weighted-homogeneous representation.

\noindent\textbf{Step 3: Truncating the generators to \(j<np\).}
Set \(E(T):=\sum_{i=0}^n e_iT^i\) and \(c:=(-1)^n\). Because \(E(T)\) and \(cE(-T)\) have the same \(T^n\)-coefficient, subtracting \(c\) from \(Q_n(T)=E(T)/E(-T)\) yields
\begin{equation}
E(-T)^p\bigl(Q_n(T)-c\bigr)=E(-T)^{p-1}\bigl(E(T)-cE(-T)\bigr),
\label{eq:homogeneous-q-cutoff}
\end{equation}
whose right-hand side has degree at most \(n(p-1)+(n-1)=np-1\). Since \(E(-T)^p=1+\sum_{i=1}^n(-1)^ie_i^pT^{ip}\in P_n[T]\), comparing \(T^j\)-coefficients in \eqref{eq:homogeneous-q-cutoff} for \(j\geq np\) gives
\[
q_j=-\sum_{i=1}^n(-1)^ie_i^p\,[T^{j-ip}]\bigl(Q_n(T)-c\bigr)\qquad (j\geq np),
\]
where the coefficient equals the constant \(1-c\) when \(j-ip=0\), and equals \(q_{j-ip}\) otherwise. By induction, every \(q_j\) with \(j\geq np\) is expressible over \(P_n\) in terms of \(q_1,\ldots,q_{np-1}\), and \(Q_n(T)Q_n(-T)=1\) eliminates positive even indices as in Proposition~\ref{prop:cancellation-generators}. Both steps preserve weights, yielding a weighted-homogeneous expression of weight \(|\lambda|\) for \(F_\lambda\) in \(P_n[q_j:1\leq j<np,\ j\text{ odd}]\).
\end{proof}

We now extract a finite \(P_n\)-module basis of \(J_n\) from the representatives \(F_\lambda\). View partitions as weakly decreasing \(n\)-tuples of nonnegative integers padded by \(\nu_{n+1}:=0\), of size \(|\nu|=\sum_{i=1}^n\nu_i\). Let \(\mathcal S_n\) be the set of \emph{restricted partitions}, i.e., \(p\)-strict partitions \(\nu\) satisfying, for every \(1\leq i\leq n\),
\[
\nu_i-\nu_{i+1}<p,
\qquad\text{or}\qquad
\nu_i-\nu_{i+1}=p\ \text{ and }\ p\nmid\nu_i
\]
(this adjacent-difference condition is the restricted weight condition of \cite[Section~9, before Lemma~9.8]{BrundanKleshchev2003}, extended to the last entry via \(\nu_{n+1}=0\)).

\begin{prop}[Finite module basis of \(J_n\)]
\label{prop:Jn-finite-basis}
\begin{enumerate}
\item Componentwise reduction modulo \(p\) gives a bijection \(\mathcal S_n\xrightarrow{\sim}\{0,\ldots,p-1\}^n\), so \(|\mathcal S_n|=p^n\). Every \(p\)-strict partition \(\lambda\) decomposes uniquely as
\[
\lambda=p\mu+\nu,
\]
where \(\mu\) is a partition and \(\nu\in\mathcal S_n\); conversely, every such sum is \(p\)-strict.

\item For each \(\nu\in\mathcal S_n\), take \(F_\nu\) from Lemma~\ref{lem:differential-cancellation-reps} and fix a weighted-homogeneous polynomial \(\Psi_\nu\) over \(\kk\) (with \(\operatorname{wt}(e_i^p)=pi\), \(\operatorname{wt}(q_j)=j\), and total weight \(|\nu|\)) such that
\[
F_\nu=\Psi_\nu\bigl(e_1^p,\ldots,e_n^p;\,q_j:1\leq j<np,\ j\text{ odd}\bigr),
\]
with \(F_0=\Psi_0=1\). Then
\[
J_n=P_n[\Gamma]=\bigoplus_{\nu\in\mathcal S_n}P_nF_\nu.
\]
Moreover, setting \(\mu_{n+1}:=0\) and \(E_\mu:=\prod_{i=1}^n e_i^{p(\mu_i-\mu_{i+1})}\), each product \(E_\mu F_\nu\) is homogeneous of degree \(|p\mu+\nu|\) with leading term \(h^{p\mu+\nu}\), and the products \(E_\mu F_\nu\) form a \(\kk\)-basis of \(J_n\).
\end{enumerate}
\end{prop}

\begin{proof}
\textup{(1)} Fix residues \(r_1,\ldots,r_n\in\{0,\ldots,p-1\}\) and set \(r_{n+1}:=0\). For \(1\leq i\leq n\), set \(\delta_i:=p\) if \(r_i=r_{i+1}\ne 0\), and otherwise let \(\delta_i\) be the least nonnegative residue of \(r_i-r_{i+1}\) modulo \(p\) (in the first case, a zero difference would repeat a positive part not divisible by \(p\)). Because equal parts of a partition are adjacent, any \(p\)-strict partition \(\lambda\) (with \(\lambda_{n+1}=0\)) having componentwise residues \((r_1,\ldots,r_n)\) has adjacent differences of the form
\[
\lambda_i-\lambda_{i+1}=\delta_i+pb_i,\qquad b_i\in\ZZ_{\geq 0}.
\]
The restricted condition selects precisely \(b_i=0\) for all \(i\): every \(\delta_i\) is allowed, while \(\delta_i+p>p\) unless \(\delta_i=0\), in which case \(r_i=0\) forbids a difference of \(p\). Taking tail sums gives the unique restricted representative \(\nu\in\mathcal S_n\) and partition \(\mu\):
\[
\nu_i=\sum_{j=i}^n\delta_j,\qquad \mu_i=\sum_{j=i}^n b_j,\qquad \lambda=p\mu+\nu.
\]
Conversely, for any partition \(\mu\) (with adjacent differences \(b_i=\mu_i-\mu_{i+1}\), \(\mu_{n+1}=0\)) and \(\nu\in\mathcal S_n\), the same difference formula shows that \(p\mu+\nu\) is \(p\)-strict.

\textup{(2)} Since the leading term of \(e_i\) is \(h_1\cdots h_i\), the exponent of \(h_j\) in the leading term of \(E_\mu\) is \(p\sum_{i=j}^n(\mu_i-\mu_{i+1})=p\mu_j\), so \(E_\mu F_\nu\) is homogeneous of degree \(p|\mu|+|\nu|\) with leading term \(h^{p\mu+\nu}\). By \textup{(1)}, in each degree \(d\) these leading terms biject onto the \(p\)-strict partitions of \(d\) of length at most \(n\). By Lemma~\ref{lem:differential-cancellation-reps}, every nonzero homogeneous polynomial \(f\in J_n\) of degree \(d\) has a \(p\)-strict leading partition; subtracting the matching scalar multiple of \(E_\mu F_\nu\) leaves either zero or a strictly smaller leading partition in degree \(d\). Hence the products \(E_\mu F_\nu\) with \(|p\mu+\nu|=d\) span the homogeneous polynomials of degree \(d\) in \(J_n\); since \(J_n\) is graded by total degree, all products \(E_\mu F_\nu\) span \(J_n\), and distinct leading terms give \(\kk\)-linear independence.

Since the differences \(\mu_i-\mu_{i+1}\) range freely over \(\ZZ_{\geq 0}^n\), the \(E_\mu\) form the monomial \(\kk\)-basis of \(P_n\). Grouping by \(\nu\) yields \(J_n=\bigoplus_{\nu\in\mathcal S_n}P_nF_\nu\). Since each \(F_\nu\) lies in \(P_n[\Gamma]\subseteq J_n\), we also have \(J_n=P_n[\Gamma]\).
\end{proof}

Replacing each \(e_i^p\) by \(a_i\) (leaving \(q_j\) unchanged) in each fixed polynomial \(\Psi_\nu\) lifts the \(P_n\)-basis \(\{F_\nu\}\) of \(J_n\) to an \(A\)-basis of \(\ker\nabla=H\).

\begin{prop}[Difference-cancellation ring and its free \(A\)-basis]
\label{prop:finite-difference-kernel}
Using the fixed weighted-homogeneous polynomials \(\Psi_\nu\) of Proposition~\ref{prop:Jn-finite-basis}, define
\[
G_\nu:=\Psi_\nu\bigl(a_1,\ldots,a_n;\,q_j:1\leq j<np,\ j\text{ odd}\bigr)\in H
\qquad (\nu\in\mathcal S_n).
\]
Then \(G_0=1\), each \(G_\nu\) has total \(h\)-degree \(|\nu|\) and top homogeneous component \(F_\nu\), and
\[
\ker\nabla=H=A[\Gamma]=\bigoplus_{\nu\in\mathcal S_n}AG_\nu.
\]
In particular, \(H\) is a free \(A\)-module of rank \(p^n\).
\end{prop}

\begin{proof}
By \eqref{eq:a-leading-term}, \(a_i\) has top homogeneous component \(e_i^p\) of degree \(pi\). Weighted homogeneity of \(\Psi_\nu\) implies that \(G_\nu\) has total degree \(|\nu|\), top homogeneous component \(F_\nu\ne 0\), and \(G_0=1\). For each partition \(\mu\) of length at most \(n\) (with \(\mu_{n+1}:=0\)), set
\[
A_\mu:=\prod_{i=1}^n a_i^{\,\mu_i-\mu_{i+1}}.
\]
The \(A_\mu\) form the monomial \(\kk\)-basis of the polynomial ring \(A\), and \(A_\mu G_\nu\) has top homogeneous component \(E_\mu F_\nu\) of degree \(p|\mu|+|\nu|\). By Proposition~\ref{prop:Jn-finite-basis}, these top components form a homogeneous \(\kk\)-basis of \(J_n\), so in degree-first lexicographic order the products \(A_\mu G_\nu\) have pairwise distinct monic leading terms \(h^{p\mu+\nu}\).

Take any nonzero \(f=\sum_{s=0}^d f_s\in\ker\nabla\) with \(f_d\ne 0\). As noted before Lemma~\ref{lem:differential-cancellation-reps}, the degree-\((d-1)\) component of \(\nabla f=0\) yields \(\partial_t\rho(f_d)=0\) for \(d\geq 1\) (and trivially for \(d=0\)), so \(f_d\in J_n\). Expanding \(f_d=\sum_{p|\mu|+|\nu|=d}c_{\mu,\nu}E_\mu F_\nu\) and subtracting \(\sum c_{\mu,\nu}A_\mu G_\nu\in H\) eliminates the degree-\(d\) component while staying in \(\ker\nabla\). Repeating in decreasing degree (using \(G_0=1\) in degree \(0\)) expresses \(f\in\sum_{\nu\in\mathcal S_n}AG_\nu\), proving \(\ker\nabla=H=\sum_\nu AG_\nu\).

If there were a nontrivial \(A\)-linear relation \(\sum_\nu b_\nu G_\nu=0\), expanding each \(b_\nu\) in the monomial basis \(\{A_\mu\}\) would give a nontrivial \(\kk\)-linear relation among the \(A_\mu G_\nu\), contradicting that their leading terms \(h^{p\mu+\nu}\) are distinct. Thus \(H=\bigoplus_{\nu\in\mathcal S_n}AG_\nu\) is a free \(A\)-module of rank \(|\mathcal S_n|=p^n\).
\end{proof}

\section{Harish--Chandra isomorphisms and the multiplication map}\label{sec:hc-isomorphism}

Throughout this section we retain the notation of Section~\ref{sec:cartan-basis}. Using conjugation invariance, we first lift the free \(A\)-basis of \(H\) to a free \(\Zp\)-basis of \(\Pq\) of rank \(p^n\), which immediately gives the fraction-field equality \((\Pq)_K=\Zsup(U_K)\); the remaining task is thus an integrality problem, namely ruling out denominators of \(\Zsup(\U)\) relative to \(\Pq\). To this end, the second half of the section introduces the finite free \(\Zp\)-algebra \(N:=\Zp\otimes_{A,\iota}B\) and embeds \(\Pq\) into it.

Recall the \(p\)-center matrix \(Y=(Z_{ij})\) from Section~\ref{sec:preliminaries}, and write its characteristic polynomial as
\[
\det(TI-Y)=T^n-c_1T^{n-1}+\cdots+(-1)^nc_n,
\]
noting in particular that \(c_1=\sum_{i=1}^n Z_{ii}\). Set
\[
R_{\mathrm{ad}}:=\kk[c_1,\ldots,c_n]\subseteq\Zp,
\qquad
A_C:=R_{\mathrm{ad}}[C_q]\subseteq\U,
\]
where \(C_q\) is the algebra of reduced cancellation generators from Definition~\ref{defn:reduced-cancellation-algebra}.

\begin{lem}[Harish--Chandra images of the characteristic coefficients]
\label{lem:characteristic-coefficients}
For each \(1\leq j\leq n\), we have \(\HC(c_j)=a_j\). The elements \(c_1,\ldots,c_n\) are algebraically independent over \(\kk\), and the \(\kk\)-algebra isomorphism
\[
\iota\colon A\xrightarrow{\ \sim\ }R_{\mathrm{ad}},
\qquad a_j\longmapsto c_j,
\]
has inverse \(\HC|_{R_{\mathrm{ad}}}\).
\end{lem}

\begin{proof}
For any \(x\in\U\), the Cartan bimodule property of \(\HC\) yields \(\HC(Z_{ii}x)=u_i\HC(x)\). For \(i\ne j\), centrality of \(Z_{ij}\) gives \(Z_{ij}x=xe_{ij}^p\in\U\mathfrak n^+\) if \(i<j\) and \(Z_{ij}x=e_{ij}^px\in\mathfrak n^-\U\) if \(i>j\), so \(\HC(Z_{ij}x)=0\). Hence \(\HC\) sends \(Y\) entrywise to \(\diag(u_1,\ldots,u_n)\). Since \(\Zp\subseteq\Zsup(\U)_{\barzero}\), Lemma~\ref{lem:hc-over-R}\textup{(3)} implies that \(\HC|_{\Zp}\) is a unital algebra homomorphism; applying it coefficientwise to \(\det(TI-Y)\) gives
\[
\HC\bigl(\det(TI-Y)\bigr)=\prod_{i=1}^n(T-u_i),
\]
whence \(\HC(c_j)=e_j(u)=a_j\). Since \(a_1,\ldots,a_n\) are algebraically independent over \(\kk\) by Lemma~\ref{lem:B-free-over-A}, the assignment \(a_j\mapsto c_j\) defines a surjective homomorphism \(\iota\colon A\to R_{\mathrm{ad}}\) whose composite with \(\HC\) is the inclusion \(A\hookrightarrow U(\h)\). Thus \(\iota\) is injective, the \(c_j\) are algebraically independent, and \(\HC|_{R_{\mathrm{ad}}}=\iota^{-1}\).
\end{proof}

\begin{thm}[Harish--Chandra isomorphisms and free bases]\label{thm:hc-isomorphism-free-bases}
The Harish--Chandra projection restricts to \(\kk\)-algebra isomorphisms
\[
\HC\colon R_{\mathrm{ad}}\xrightarrow{\ \sim\ }A,
\qquad
\beta:=\HC|_{A_C}\colon A_C\xrightarrow{\ \sim\ }H,
\]
where the first map is \(\iota^{-1}\) and \(\beta(rx)=\iota^{-1}(r)\beta(x)\) for all \(r\in R_{\mathrm{ad}}\) and \(x\in A_C\). Letting \(z_\nu:=\beta^{-1}(G_\nu)\) for each \(\nu\in\mathcal S_n\), where \((G_\nu)_{\nu\in\mathcal S_n}\) is the \(A\)-basis of \(H\) from Proposition~\ref{prop:finite-difference-kernel}, we have
\[
A_C=\bigoplus_{\nu\in\mathcal S_n}R_{\mathrm{ad}}z_\nu.
\]
Moreover, multiplication induces an isomorphism of \(\Zp\)-algebras
\[
\mu\colon\Zp\otimes_{R_{\mathrm{ad}}}A_C\xrightarrow{\ \sim\ }\Pq,
\qquad o\otimes x\longmapsto ox,
\]
and consequently \(\Pq=\bigoplus_{\nu\in\mathcal S_n}\Zp z_\nu\); in particular, \(A_C\) and \(\Pq\) are free modules of rank \(p^n\) over \(R_{\mathrm{ad}}\) and \(\Zp\), respectively.
\end{thm}

\begin{proof}
\noindent\textbf{Step 1: The invariant Harish--Chandra isomorphism.}
By Lemma~\ref{lem:characteristic-coefficients},
\begin{equation}
\HC\colon R_{\mathrm{ad}}\xrightarrow{\ \sim\ }A
\label{eq:hc-rad-iso}
\end{equation}
is an isomorphism with inverse \(\iota\). To apply Lemma~\ref{lem:conjugation-invariant-hc} to \(A_C\), we verify that \(A_C\subseteq\mathscr Z_\kk^{\,G}\). For any \(s\in\GL_n(\kk)\), write \(s^{(p)}:=(s_{ij}^p)\). Combining Setup~\ref{setup:conjugation-invariance} with the Frobenius-semilinearity of \(\zeta(x)=x^p-x^{[p]}\) (\cite[Section~2.3]{WZ09}) gives
\[
\operatorname{Ad}_s(Z_{ij})=\sum_{u,v}s_{ui}^p(s^{-1})_{jv}^pZ_{uv},
\qquad
\operatorname{Ad}_s(Y)=s^{(p)T}Y\bigl(s^{(p)T}\bigr)^{-1},
\]
where \(T\) denotes matrix transpose. Thus \(\operatorname{Ad}_s\) fixes every characteristic coefficient \(c_j\) (even though it need not fix individual entries \(Z_{ij}\)), so \(\mathcal C_{\mathbf T}(c_j)=c_j\) by Remark~\ref{rem:pointwise-conjugation-test}. Since each \(\widehat q_j\) is conjugation-invariant (Definition~\ref{defn:reduced-cancellation-algebra}), we have \(A_C\subseteq\mathscr Z_\kk^{\,G}\).

By Definition~\ref{defn:reduced-cancellation-algebra} and Proposition~\ref{prop:cancellation-generators}, the elements \(\HC(\widehat q_j)=q_j\) (with \(q_j\) reduced modulo \(p\)) for positive odd \(j\) generate \(\Gamma\) over \(\kk\). Combining multiplicativity of \(\HC\) on the even supercenter (Lemma~\ref{lem:hc-over-R}) with \eqref{eq:hc-rad-iso} gives
\[
\HC(A_C)=A[\Gamma]=H.
\]
By Lemma~\ref{lem:conjugation-invariant-hc}, \(\beta=\HC|_{A_C}\colon A_C\to H\) is injective, hence an isomorphism satisfying \(\beta(rx)=\iota^{-1}(r)\beta(x)\).

\noindent\textbf{Step 2: Bases of \(A_C\) and \(\Zp\otimes_{R_{\mathrm{ad}}}A_C\).}
For \(x\in A_C\) and \(b_\nu\in A\), the isomorphism \(\beta\) identifies \(\beta(x)=\sum_\nu b_\nu G_\nu\) with \(x=\sum_\nu\iota(b_\nu)z_\nu\). By Proposition~\ref{prop:finite-difference-kernel}, the \(z_\nu\) therefore form an \(R_{\mathrm{ad}}\)-basis of \(A_C\). Explicitly, applying \(\beta^{-1}\) to the fixed expression for \(G_\nu\) from Section~\ref{sec:cartan-basis} replaces each \(a_i\) by \(c_i\) and each \(q_j\) by \(\widehat q_j\):
\[
z_\nu=\Psi_\nu\bigl(c_1,\ldots,c_n;\,\widehat q_j:1\leq j<np,\ j\text{ odd}\bigr).
\]
Furthermore, \(z_\nu\in A_C\subseteq\mathscr Z_\kk^{\,G}\) and \(\HC(z_\nu)=G_\nu\), so \(\deg_{\mathrm{PBW}}z_\nu=\deg G_\nu=|\nu|\) by Lemma~\ref{lem:conjugation-invariant-hc}. Extending scalars from \(R_{\mathrm{ad}}\) to \(\Zp\) yields the \(\Zp\)-basis \((1\otimes z_\nu)_{\nu\in\mathcal S_n}\) of \(\Zp\otimes_{R_{\mathrm{ad}}}A_C\), whose images \(z_\nu\) span \(\Pq=\Zp A_C\).

\noindent\textbf{Step 3: Linear independence over \(\Zp\).}
Set \(A_{\mathrm{diag}}:=\kk[u_1,\ldots,u_n]\) (without symmetry) and order monomials in \(h_1,\ldots,h_n\) by total degree followed by lexicographic order \(h_1>\cdots>h_n\). Since \(u_i=h_i^p-h_i\) and \(G_\nu\) has top homogeneous part \(F_\nu\) with leading monomial \(h^\nu\), for every \(\alpha\in\ZZ_{\geq 0}^n\) the leading monomials of \(u^\alpha\) and \(u^\alpha G_\nu\) are \(h^{p\alpha}\) and \(h^{p\alpha+\nu}\), respectively. The former confirms that \(u_1,\ldots,u_n\) are algebraically independent; in the latter, the exponent vector modulo \(p\) uniquely determines \(\nu\) by Proposition~\ref{prop:Jn-finite-basis}\textup{(1)}, after which \(p\alpha+\nu\) determines \(\alpha\). Thus the leading monomials \(h^{p\alpha+\nu}\) are pairwise distinct, proving that the \(G_\nu\) are linearly independent over \(A_{\mathrm{diag}}\).

Let \(I_{\mathrm{off}}:=(Z_{ij}:i\ne j)\subseteq\Zp\). By Proposition~\ref{prop:restricted-pbw}, \(\Zp/I_{\mathrm{off}}\simeq A_{\mathrm{diag}}\) via \(Z_{ii}\mapsto u_i\); denote the image of \(o\in\Zp\) by \(\bar o\). The generator calculation in Lemma~\ref{lem:characteristic-coefficients} gives \(\HC(ox)=\bar o\,\HC(x)\) for all \(o\in\Zp\) and \(x\in\U\), so \(\HC\) descends to an \(A_{\mathrm{diag}}\)-linear map \(\U/I_{\mathrm{off}}\U\to U(\h)\). Let \(M\) be the matrix over \(\Zp\) whose columns are the restricted PBW coordinates of the \(z_\nu\). Modulo \(I_{\mathrm{off}}\), these columns represent elements mapping to the \(A_{\mathrm{diag}}\)-independent family \((G_\nu)\); clearing denominators shows they remain independent over \(\Frac(A_{\mathrm{diag}})\), so some \(p^n\times p^n\) minor of \(M\) is nonzero modulo \(I_{\mathrm{off}}\). Hence the columns of \(M\) are linearly independent over \(K\) and therefore over \(\Zp\). Thus \(\mu\) sends a \(\Zp\)-basis to a \(\Zp\)-basis and is an isomorphism, giving \(\Pq=\bigoplus_{\nu\in\mathcal S_n}\Zp z_\nu\). In these coordinates, \(\HC(\sum_\nu o_\nu z_\nu)=\sum_\nu\bar o_\nu G_\nu\), whence \(\ker(\HC|_{\Pq})=I_{\mathrm{off}}\Pq\).
\end{proof}

\begin{cor}[Supercenter over the fraction field]\label{cor:fraction-field-supercenter}
Over \(K=\Frac(\Zp)\), we have
\[
(\Pq)_K=\Zsup(U_K),
\]
and this \(K\)-vector space has dimension \(p^n\).
\end{cor}

\begin{proof}
Localizing the \(\Zp\)-basis of Theorem~\ref{thm:hc-isomorphism-free-bases} gives \(\dim_K(\Pq)_K=p^n\). Since localization is exact, \(\Pq\subseteq\Zsup(\U)\) and \eqref{eq:supercenter-fraction-field} embed \((\Pq)_K\) into \(\Zsup(U_K)\). As \(\dim_K\Zsup(U_K)\leq p^n\) by Proposition~\ref{prop:supercenter-basic}\textup{(1)}, the inclusion is an equality of dimension \(p^n\).
\end{proof}

\begin{cor}[Relative generating bounds for \(H\) and \(\Pq\)]
\label{cor:finite-q-truncation}
We have
\[
H=A[q_j:1\leq j<np,\ j\text{ odd}],
\qquad
\Pq=\Zp[\widehat q_j:1\leq j<np,\ j\text{ odd}].
\]
\end{cor}

\begin{proof}
Set \(J:=\{j\in\ZZ_{>0}\mid j<np,\ j\text{ odd}\}\). Every basis element \(G_\nu\) of Proposition~\ref{prop:finite-difference-kernel} lies in \(A[q_j:j\in J]\) by construction, so \(H=A[q_j:j\in J]\). Under \(\beta\colon A_C\xrightarrow{\sim}H\) from Theorem~\ref{thm:hc-isomorphism-free-bases}, \(R_{\mathrm{ad}}\) corresponds to \(A\) and \(\widehat q_j\) to \(q_j\), so \(A_C=R_{\mathrm{ad}}[\widehat q_j:j\in J]\); adjoining \(\Zp\) gives \(\Pq=\Zp A_C=\Zp[\widehat q_j:j\in J]\).
\end{proof}

To control denominators when descending from \(K\) back to \(\Zp\), we extend scalars on \(B\supseteq H\) along \(\iota\colon A\xrightarrow{\sim}R_{\mathrm{ad}}\hookrightarrow\Zp\), defining
\[
N:=\Zp\otimes_{A,\iota}B,
\qquad
j_B\colon B\longrightarrow N,\quad b\longmapsto 1\otimes b.
\]
For the \(A\)-basis \(e^{\mathbf r}:=e_1^{r_1}\cdots e_n^{r_n}\) (\(0\leq r_i<p\)) of \(B\) from Lemma~\ref{lem:B-free-over-A}, base change gives
\begin{equation}
N=\bigoplus_{\mathbf r}\Zp\,b_{\mathbf r},
\qquad b_{\mathbf r}:=j_B(e^{\mathbf r}),
\label{eq:N-free-decomposition}
\end{equation}
so \(N\) is a free \(\Zp\)-module of rank \(p^n\). Since \(b_{\mathbf 0}=1\), \(\Zp\) embeds into \(N\); moreover, \(j_B(a)=\iota(a)\) for \(a\in A\), and more generally \(j_B(\sum_{\mathbf r}a_{\mathbf r}e^{\mathbf r})=\sum_{\mathbf r}\iota(a_{\mathbf r})b_{\mathbf r}\), which together with \eqref{eq:N-free-decomposition} and the injectivity of \(\iota\) shows that \(j_B\) is injective.

We next show that \(N\) is a domain by localizing at a single cyclic determinant; Section~\ref{sec:opposite-factor-defect} intersects two such localizations to prove that \(N\) is integrally closed.

\begin{lem}[Localization at a cyclic determinant]
\label{lem:cyclic-determinant-localization}
For any nonzero vector \(v\in\kk^n\), set
\[
d_v:=\det[v,Yv,\ldots,Y^{n-1}v]\in\Zp.
\]
Let \(P_v:=[v,x_2,\ldots,x_n]\), where the columns \(x_2,\ldots,x_n\) consist of independent indeterminates \(x_{ij}\) (\(1\leq i\leq n\), \(2\leq j\leq n\)), and put \(\delta_v:=\det(P_v)\). Then
\begin{align}
\Zp[d_v^{-1}]&\simeq
 \kk[c_1,\ldots,c_n,x_{ij}:1\le i\le n,\ 2\le j\le n][\delta_v^{-1}],
 \label{eq:cyclic-vector-chart}\\
N[d_v^{-1}]&\simeq
 B[x_{ij}:1\le i\le n,\ 2\le j\le n][\delta_v^{-1}].
 \label{eq:N-cyclic-vector-chart}
\end{align}
In particular, \(N\) is an integral domain and \(N_K=\Frac(N)\).
\end{lem}

\begin{proof}
Extending \(v\ne 0\) to a basis \(v,v_2,\ldots,v_n\) of \(\kk^n\) and taking \(Y_0\) to be the nilpotent shift sending each basis vector to the next (and \(v_n\mapsto 0\)) gives \(d_v(Y_0)\ne 0\), so \(d_v\ne 0\).

Let \(\epsilon_1,\ldots,\epsilon_n\) be the standard basis of \(\kk^n\), and let \(C(c)\) be the companion matrix of \(T^n-c_1T^{n-1}+\cdots+(-1)^nc_n\), normalized so that \(C(c)^{j-1}\epsilon_1=\epsilon_j\) for \(1\leq j\leq n\). Define mutually inverse homomorphisms in \eqref{eq:cyclic-vector-chart} by sending \(x_j\mapsto Y^{j-1}v\) in one direction and \(Y\mapsto P_vC(c)P_v^{-1}\) in the other: indeed, \(P_vC(c)P_v^{-1}\) has characteristic coefficients \(c_j\) and satisfies \(P_v=[v,Yv,\ldots,Y^{n-1}v]\), while Cayley--Hamilton gives
\[
Y[v,Yv,\ldots,Y^{n-1}v]=[v,Yv,\ldots,Y^{n-1}v]C(c(Y)).
\]
Since these inverse isomorphisms preserve \(a_j\mapsto c_j\), base change along \(A\to B\) yields \eqref{eq:N-cyclic-vector-chart}, under which \(j_B(b)\) corresponds to the constant polynomial \(b\) in the \(x_{ij}\).

Because \(N\) is free over the domain \(\Zp\) by \eqref{eq:N-free-decomposition}, the nonzero element \(d_v\) is a nonzerodivisor on \(N\), so \(N\hookrightarrow N[d_v^{-1}]\). By \eqref{eq:N-cyclic-vector-chart}, \(N[d_v^{-1}]\) is a localization of a polynomial ring over the domain \(B\), hence a domain; thus \(N\) and its localization \(N_K\) are domains. As \(N_K\) is finite-dimensional over \(K\) by \eqref{eq:N-free-decomposition}, multiplication by any nonzero element of \(N_K\) is injective and therefore surjective, so \(N_K\) is a field containing \(N\) inside \(\Frac(N)\), whence \(N_K=\Frac(N)\).
\end{proof}

\begin{lem}[Localization at the opposite-pair factor]\label{lem:opposite-pair-localization}
The element \(\Phi:=\prod_{1\leq i<j\leq n}(u_i+u_j)\in A\) is nonzero and satisfies \(\Phi B\subseteq\Gamma\subseteq H\) and \(H[1/\Phi]=B[1/\Phi]\).
\end{lem}

\begin{proof}
The product \(\Phi\) is symmetric in \(u_1,\ldots,u_n\) with nonzero factors, so \(0\ne\Phi\in A\). Since \(u_1+u_2=(h_1+h_2)^p-(h_1+h_2)\) vanishes whenever \(h_1+h_2=0\), for every \(b\in B\) the symmetric polynomial \(\Phi b\) vanishes at both \((t,-t,h_3,\ldots,h_n)\) and \((0,0,h_3,\ldots,h_n)\); Proposition~\ref{prop:cancellation-generators} therefore yields \(\Phi b\in\Gamma\subseteq H\). Writing \(b=(\Phi b)/\Phi\) for \(b\in B\) gives \(H[1/\Phi]=B[1/\Phi]\).
\end{proof}

\begin{lem}[Embedding \(\Pq\) into \(N\)]
\label{lem:pq-embedding-into-N}
Retain \(\beta\colon A_C\xrightarrow{\sim}H\) from Theorem~\ref{thm:hc-isomorphism-free-bases}. The formula
\[
\jmath_q\colon\Pq\longrightarrow N,
\qquad
\jmath_q\left(\sum_{\nu\in\mathcal S_n}o_\nu z_\nu\right)
=\sum_{\nu\in\mathcal S_n}o_\nu j_B(G_\nu)
\qquad (o_\nu\in\Zp)
\]
defines an injective \(\Zp\)-algebra homomorphism extending \(j_B\circ\beta\) on \(A_C\), and satisfies
\[
\iota(\Phi)N\subseteq\jmath_q(\Pq),
\qquad
(\jmath_q)_K\colon(\Pq)_K\xrightarrow{\ \sim\ }N_K.
\]
\end{lem}

\begin{proof}
The algebra maps \(j_B\circ\beta\colon A_C\to N\) and \(\Zp\hookrightarrow N\) agree on \(R_{\mathrm{ad}}\), since \(\beta|_{R_{\mathrm{ad}}}=\iota^{-1}\) and \(j_B(a)=\iota(a)\) for \(a\in A\). By the multiplication isomorphism \(\mu\colon\Zp\otimes_{R_{\mathrm{ad}}}A_C\xrightarrow{\sim}\Pq\) of Theorem~\ref{thm:hc-isomorphism-free-bases}, they induce a \(\Zp\)-algebra homomorphism \(\jmath_q\colon\Pq\to N\) sending \(z_\nu\mapsto j_B(G_\nu)\), which is precisely the displayed formula.

For every \(b\in B\), Lemma~\ref{lem:opposite-pair-localization} gives \(\Phi b\in H=\beta(A_C)\), whence \(\iota(\Phi)j_B(b)=j_B(\Phi b)\in j_B(H)=\jmath_q(A_C)\subseteq\jmath_q(\Pq)\). Since \(N\) is generated as a \(\Zp\)-module by \(j_B(B)\), we obtain \(\iota(\Phi)N\subseteq\jmath_q(\Pq)\). Localizing at \(K=\Frac(\Zp)\) (where \(\iota(\Phi)\ne 0\) is invertible), the map \((\jmath_q)_K\colon(\Pq)_K\to N_K\) is a surjection between two \(K\)-vector spaces of the same dimension \(p^n\) (Theorem~\ref{thm:hc-isomorphism-free-bases} and \eqref{eq:N-free-decomposition}), hence an isomorphism. Because \(\Pq\) is free over the domain \(\Zp\), \(\Pq\hookrightarrow(\Pq)_K\) is injective, and therefore \(\jmath_q\) is injective.
\end{proof}

\section{The opposite-pair factor and the defect map}\label{sec:opposite-factor-defect}

Retaining the notation of Section~\ref{sec:hc-isomorphism}, we establish an integrally closed upper bound for \(\Zsup(\U)\) and concentrate its discrepancy with \(\Pq\) along a single irreducible hypersurface. Intersecting localizations at two coprime cyclic determinants shows that \(N\) is integrally closed and yields the sandwich inclusion \(\Pq\subseteq\Zsup(\U)\subseteq N\); primality of the opposite-pair factor \(F_{\mathrm{opp}}\) then makes the defect module \(Q:=N/\Pq\) torsion-free over the domain \(\Zp/(F_{\mathrm{opp}})\), reducing \(\Zsup(\U)=\Pq\) to a residue-field check for the conductor-defect map \(\delta\colon Q\to\U/F_{\mathrm{opp}}\U\) at a single maximal ideal.

\begin{lem}[Two coprime cyclic determinants]
\label{lem:two-cyclic-determinants}
For the standard coordinate columns \(\epsilon_1,\epsilon_2\in\kk^n\), define
\[
d_i:=\det[\epsilon_i,Y\epsilon_i,\ldots,Y^{n-1}\epsilon_i]\in\Zp
\qquad (i=1,2).
\]
Then \(d_1\) and \(d_2\) are coprime in \(\Zp\).
\end{lem}

\begin{proof}
Reorder the standard basis as \(v_1,\ldots,v_n\) with \(v_1=\epsilon_1\) and \(v_n=\epsilon_2\), and specialize \(Y\) to the tridiagonal matrix \(T\) of indeterminates with subdiagonal entries \(\ell_i=T_{i+1,i}\) and superdiagonal entries \(r_i=T_{i,i+1}\). For each \(1\leq j<n\), the vector \(T^jv_1\) lies in \(\operatorname{span}(v_1,\ldots,v_{j+1})\) with \(v_{j+1}\)-coordinate \(\ell_1\cdots\ell_j\); symmetrically, reading from \(v_n\) yields \(r_{n-1}\cdots r_{n-j}\). Hence, up to sign,
\[
d_1(T)=\pm\prod_{i=1}^{n-1}\ell_i^{\,n-i},
\qquad
d_2(T)=\pm\prod_{i=1}^{n-1}r_i^{\,i},
\]
which are coprime monomials. Since the columns of \(d_i\) have homogeneous degrees \(0,1,\ldots,n-1\) in the entries of \(Y\), each \(d_i\) is homogeneous of degree \(\binom{n}{2}\), so any nonconstant common factor \(g\in\Zp\) of \(d_1\) and \(d_2\) must be homogeneous of positive degree. Setting the entries outside the three diagonals to zero cannot annihilate \(g\) (because \(d_1(T)\ne 0\)) and preserves its positive degree, yielding a nonconstant common factor of \(d_1(T)\) and \(d_2(T)\), a contradiction.
\end{proof}

\begin{lem}[Integral closedness of \(N\)]
\label{lem:N-integrally-closed}
The ring \(N\) is an integrally closed domain, a free \(\Zp\)-module of rank \(p^n\), and satisfies \(N_K=\Frac(N)\).
\end{lem}

\begin{proof}
By \eqref{eq:N-free-decomposition} and Lemma~\ref{lem:cyclic-determinant-localization}, \(N\) is a free \(\Zp\)-module of rank \(p^n\) with basis \((b_{\mathbf r})\), is an integral domain, and satisfies \(N_K=\Frac(N)\). For the two cyclic determinants \(d_1,d_2\) of Lemma~\ref{lem:two-cyclic-determinants}, since \(B\) is a polynomial ring over \(\kk\), \eqref{eq:N-cyclic-vector-chart} identifies each \(N[d_i^{-1}]\) (\(i=1,2\)) with a localization of a polynomial ring over \(\kk\); hence both are unique factorization domains and therefore integrally closed \cite[Tags~0BC1, 0AFV, and~00GY]{StacksProject}, with fraction field \(\Frac(N)\).

We claim that in \(\Frac(N)\),
\[
N=N[d_1^{-1}]\cap N[d_2^{-1}].
\]
The inclusion \(\subseteq\) is immediate. Take \(z\in N[d_1^{-1}]\cap N[d_2^{-1}]\subseteq N_K\) and write \(z=\sum_{\mathbf r}f_{\mathbf r}b_{\mathbf r}\) uniquely with \(f_{\mathbf r}\in K\). Localizing \eqref{eq:N-free-decomposition} gives \(N[d_i^{-1}]=\bigoplus_{\mathbf r}\Zp[d_i^{-1}]\,b_{\mathbf r}\), so uniqueness of coefficients over \(K\) forces \(f_{\mathbf r}\in\Zp[d_1^{-1}]\cap\Zp[d_2^{-1}]\). Writing a nonzero \(f_{\mathbf r}=a/b\) in lowest terms in the unique factorization domain \(\Zp\), the denominator \(b\) divides powers of both \(d_1\) and \(d_2\). By Lemma~\ref{lem:two-cyclic-determinants}, \(d_1\) and \(d_2\) share no common irreducible factor, so \(b\) is a unit and every \(f_{\mathbf r}\in\Zp\); thus \(z\in N\), establishing the claim.

Finally, any \(z\in\Frac(N)\) integral over \(N\) is integral over both \(N[d_1^{-1}]\) and \(N[d_2^{-1}]\), hence lies in their intersection \(N\) since both are integrally closed. Thus \(N\) is integrally closed.
\end{proof}

We next verify that \(A/\Phi A\) is an integral domain, which will yield the primality of the opposite-pair factor.

\begin{lem}[The opposite-pair quotient \(A/\Phi A\)]
\label{lem:opposite-pair-quotient}
View \(A=\kk[a_1,\ldots,a_n]\) as the ring of symmetric polynomials in independent variables \(u_1,\ldots,u_n\) (with \(a_j=e_j(u_1,\ldots,u_n)\)), and retain \(\Phi=\prod_{1\leq i<j\leq n}(u_i+u_j)\in A\). Then \(A/\Phi A\) is an integral domain.
\end{lem}

\begin{proof}
Consider the substitution homomorphism
\[
\sigma_u\colon A\longrightarrow\kk[v,u_3,\ldots,u_n],
\qquad F\longmapsto F(v,-v,u_3,\ldots,u_n).
\]
For \(F\in A\), we have \(\sigma_u(F)=0\) if and only if \((u_1+u_2)\mid F\) in \(\kk[u_1,\ldots,u_n]\); by symmetry, every pairwise nonassociate linear prime \(u_i+u_j\) (\(1\leq i<j\leq n\)) divides \(F\), so \(\Phi\mid F\), and symmetry of \(F\) and \(\Phi\) gives \(F/\Phi\in A\). Conversely \(\sigma_u(\Phi)=0\), whence \(\ker\sigma_u=\Phi A\). Thus \(A/\Phi A\) embeds into the polynomial ring \(\kk[v,u_3,\ldots,u_n]\) and is an integral domain.
\end{proof}

Retaining \(\Phi\in A\) and the isomorphism \(\iota=(\HC|_{R_{\mathrm{ad}}})^{-1}\colon A\xrightarrow{\sim}R_{\mathrm{ad}}\), define the \emph{opposite-pair factor}
\[
F_{\mathrm{opp}}:=\iota(\Phi)\in R_{\mathrm{ad}}\subseteq\Zp.
\]
Under the diagonal specialization \(Z_{ij}\mapsto\delta_{ij}u_i\), \(F_{\mathrm{opp}}\) maps to \(\prod_{i<j}(u_i+u_j)\), and Lemma~\ref{lem:pq-embedding-into-N} gives \(F_{\mathrm{opp}}N\subseteq\jmath_q(\Pq)\).

\begin{lem}[Primality of the opposite-pair factor]
\label{lem:opposite-factor-primality}
The element \(F_{\mathrm{opp}}\) is nonzero and irreducible in the UFD \(\Zp\); hence \((F_{\mathrm{opp}})\) is a prime ideal of \(\Zp\).
\end{lem}

\begin{proof}
Specialize \(Y\) to the lower bidiagonal matrix with diagonal entries \(t_1,\ldots,t_n\), subdiagonal entries \(\ell_1,\ldots,\ell_{n-1}\), and all other entries zero. Its characteristic coefficients are \(e_j(t_1,\ldots,t_n)\), so \(F_{\mathrm{opp}}=\iota(\Phi)\) restricts to \(\prod_{i<j}(t_i+t_j)\); on the other hand, the matrix \([\epsilon_1,Y\epsilon_1,\ldots,Y^{n-1}\epsilon_1]\) becomes upper triangular with diagonal entries \(1,\ell_1,\ell_1\ell_2,\ldots,\ell_1\cdots\ell_{n-1}\), so \(d_1\) restricts to the nonzero monomial \(\prod_{i=1}^{n-1}\ell_i^{\,n-i}\). Because these two restrictions involve disjoint sets of variables and homogeneity of \(d_1\) ensures that any nonconstant factor of \(d_1\) retains positive degree under this specialization (as in Lemma~\ref{lem:two-cyclic-determinants}), \(d_1\) and \(F_{\mathrm{opp}}\) are coprime in \(\Zp\).

In the UFD \(\Zp\), coprimality implies that \(F_{\mathrm{opp}}\mid d_1^kb\) forces \(F_{\mathrm{opp}}\mid b\), so \(d_1\) is a nonzerodivisor on \(\Zp/(F_{\mathrm{opp}})\). Localizing at \(d_1\) and applying \eqref{eq:cyclic-vector-chart} (which identifies \(c_j=\iota(a_j)\) and hence \(F_{\mathrm{opp}}\) with \(\Phi\)) yields
\[
\Zp/(F_{\mathrm{opp}})\longhookrightarrow\bigl(\Zp/(F_{\mathrm{opp}})\bigr)[1/d_1]
\simeq (A/\Phi A)[X][1/\delta_{\epsilon_1}],
\]
where \(X\) stands for the entries of the independent columns \(x_2,\ldots,x_n\). Since \(A/\Phi A\) is a domain by Lemma~\ref{lem:opposite-pair-quotient} and \(\delta_{\epsilon_1}=\det[\epsilon_1,x_2,\ldots,x_n]\) is a nonzero polynomial in \(X\) over \(\kk\), the right-hand ring is a nonzero domain, and so is its subring \(\Zp/(F_{\mathrm{opp}})\).
\end{proof}

\begin{prop}[Sandwich inclusion for \(\Zsup(\U)\)]
\label{prop:supercenter-sandwich}
Identifying \(N_K\) via \((\jmath_q)_K^{-1}\) with the subfield \((\Pq)_K=\Zsup(U_K)\subseteq U_K\) (Lemma~\ref{lem:pq-embedding-into-N} and Corollary~\ref{cor:fraction-field-supercenter}), we have inclusions of finite \(\Zp\)-modules
\[
\Pq\subseteq\Zsup(\U)\subseteq N,
\qquad\text{and}\qquad
F_{\mathrm{opp}}N\subseteq\Pq.
\]
\end{prop}

\begin{proof}
Via \((\jmath_q)_K^{-1}\) we work inside the common field \((\Pq)_K=N_K=\Frac(N)\) (Lemma~\ref{lem:N-integrally-closed}). By Definition~\ref{defn:reduced-cancellation-algebra} we have \(\Pq\subseteq\Zsup(\U)\), while the embedding \(\U\hookrightarrow U_K\) together with \eqref{eq:supercenter-fraction-field} and Corollary~\ref{cor:fraction-field-supercenter} places \(\Zsup(\U)\) inside \((\Pq)_K\). By Proposition~\ref{prop:supercenter-basic}, \(\Zsup(\U)\) is a finite commutative \(\Zp\)-algebra, so every element of \(\Zsup(\U)\) is integral over \(\Zp\) \cite[Lemma~10.36.3, Tag~00GK]{StacksProject} and hence over \(N\); by the integral closedness of \(N\) (Lemma~\ref{lem:N-integrally-closed}), it lies in \(N\). Finally, \(F_{\mathrm{opp}}N\subseteq\Pq\) is precisely \(\iota(\Phi)N\subseteq\jmath_q(\Pq)\) from Lemma~\ref{lem:pq-embedding-into-N}.
\end{proof}

Let \(Q:=N/\Pq\) be the quotient \(\Zp\)-module. Proposition~\ref{prop:supercenter-sandwich} embeds \(\Zsup(\U)/\Pq\) into \(Q\).

\begin{prop}[Torsion-freeness of the defect module]
\label{prop:defect-module-torsion-free}
Set \(Q:=N/\Pq\). Then
\[
F_{\mathrm{opp}}Q=0,
\qquad\text{and}\qquad
Q\text{ is torsion-free over the integral domain }\Zp/(F_{\mathrm{opp}}).
\]
\end{prop}

\begin{proof}
Write \(S:=\Zp/(F_{\mathrm{opp}})\). By Proposition~\ref{prop:supercenter-sandwich}, \(F_{\mathrm{opp}}N\subseteq\Pq\subseteq N\), so \(F_{\mathrm{opp}}Q=0\). Since \(F_{\mathrm{opp}}\ne 0\) in the domain \(N\), multiplication by \(F_{\mathrm{opp}}\) induces an injective \(S\)-module homomorphism
\[
Q=N/\Pq\xrightarrow{\ \sim\ }F_{\mathrm{opp}}N/F_{\mathrm{opp}}\Pq\longhookrightarrow\Pq/F_{\mathrm{opp}}\Pq,
\qquad x+\Pq\longmapsto F_{\mathrm{opp}}x+F_{\mathrm{opp}}\Pq.
\]
By Theorem~\ref{thm:hc-isomorphism-free-bases}, the classes of the \(z_\nu\) form an \(S\)-basis of \(\Pq/F_{\mathrm{opp}}\Pq\). Since \(S\) is a domain by Lemma~\ref{lem:opposite-factor-primality}, the free \(S\)-module \(\Pq/F_{\mathrm{opp}}\Pq\), and hence its submodule \(Q\), is torsion-free.
\end{proof}

The following commutative-algebra lemma allows us to detect injectivity of a linear map from a torsion-free module to a free module at a single maximal ideal.

\begin{lem}[Lifting injectivity from a residue field]
\label{lem:lifting-injectivity-residue}
Let \(S\) be an integral domain, let \(M\) be a finitely generated torsion-free \(S\)-module, let \(T\) be a finite free \(S\)-module, and let \(\psi\colon M\to T\) be \(S\)-linear. If there exists a maximal ideal \(\mathfrak s\subseteq S\) such that the reduced map
\[
\overline\psi\colon M/\mathfrak sM\longrightarrow T/\mathfrak sT
\]
is injective, then \(\psi\) is injective.
\end{lem}

\begin{proof}
Put \(d:=\dim_{S/\mathfrak s}(M/\mathfrak sM)\), and lift an \((S/\mathfrak s)\)-basis of \(M/\mathfrak sM\) to elements \(m_1,\ldots,m_d\in M\). Since localization at \(\mathfrak s\) leaves \(M/\mathfrak sM\) unchanged, Nakayama's lemma \cite[Lemma~10.20.1(8), Tag~00DV]{StacksProject} implies that the map \(\alpha\colon S_{\mathfrak s}^d\to M_{\mathfrak s}\) sending the standard basis to \(m_1/1,\ldots,m_d/1\) is surjective. Consider the composite
\[
S_{\mathfrak s}^d\xrightarrow{\ \alpha\ }M_{\mathfrak s}\xrightarrow{\ \psi_{\mathfrak s}\ }T_{\mathfrak s}.
\]
If \(d>0\), injectivity of \(\overline\psi\) produces a \(d\times d\) minor of the matrix of \(\psi_{\mathfrak s}\circ\alpha\) that is nonzero modulo \(\mathfrak s\), hence a unit in \(S_{\mathfrak s}\). Thus \(\psi_{\mathfrak s}\circ\alpha\) is injective, which forces \(\alpha\) to be an isomorphism and \(\psi_{\mathfrak s}\) to be injective. If \(d=0\), surjectivity of \(\alpha\) gives \(M_{\mathfrak s}=0\), yielding the same conclusion.

Because \(M\) is torsion-free over \(S\), the localization map \(M\to M_{\mathfrak s}\) is injective (if \(x/1=0\), then \(sx=0\) for some \(s\in S\setminus\mathfrak s\), so \(x=0\)). Consequently \(\psi\) is injective.
\end{proof}

\begin{cor}[The conductor-defect map and its kernel]
\label{cor:conductor-defect-map}
Working under the identification of Proposition~\ref{prop:supercenter-sandwich} inside \(U_K\) (so \(\Pq\subseteq\Zsup(\U)\subseteq N\subseteq U_K\) and \(F_{\mathrm{opp}}N\subseteq\Pq\)), set \(S:=\Zp/(F_{\mathrm{opp}})\) and \(Q:=N/\Pq\). Then the formula
\[
\delta\colon Q\longrightarrow\U/F_{\mathrm{opp}}\U,
\qquad
x+\Pq\longmapsto F_{\mathrm{opp}}x+F_{\mathrm{opp}}\U
\]
defines an \(S\)-linear map from the finitely generated torsion-free \(S\)-module \(Q\) to the finite free \(S\)-module \(\U/F_{\mathrm{opp}}\U\), with kernel
\[
\ker\delta=(N\cap\U)/\Pq=\Zsup(\U)/\Pq.
\]
Moreover, for any maximal ideal \(\mathfrak m\subseteq\Zp\) containing \(F_{\mathrm{opp}}\), writing \(\mathfrak s:=\mathfrak m/(F_{\mathrm{opp}})\), reduction modulo \(\mathfrak s\) yields the \(\kk\)-linear map
\[
\delta_{\mathfrak m}\colon Q/\mathfrak sQ\longrightarrow\U/\mathfrak m\U.
\]
\end{cor}

\begin{proof}
For every \(x\in N\), we have \(F_{\mathrm{opp}}x\in\Pq\subseteq\U\). Hence \(\delta\) is well-defined and is the composite of the injection \(Q\hookrightarrow\Pq/F_{\mathrm{opp}}\Pq\) of Proposition~\ref{prop:defect-module-torsion-free} (which also establishes torsion-freeness of \(Q\) over \(S\)) with the \(S\)-linear map \(\Pq/F_{\mathrm{opp}}\Pq\to\U/F_{\mathrm{opp}}\U\) induced by \(\Pq\hookrightarrow\U\) (not assumed injective). The finite \(\Zp\)-basis of \(N\) in \eqref{eq:N-free-decomposition} projects to a finite \(S\)-generating set of \(Q\), while reducing the restricted PBW basis of Proposition~\ref{prop:restricted-pbw} modulo \(F_{\mathrm{opp}}\) gives \(\U/F_{\mathrm{opp}}\U=\bigoplus_{\alpha\in\mathcal I}S(b_\alpha+F_{\mathrm{opp}}\U)\), showing that \(\U/F_{\mathrm{opp}}\U\) is finite free over \(S\).

Because \(\U\hookrightarrow U_K\) and \(F_{\mathrm{opp}}\ne 0\), the condition \(\delta(x+\Pq)=0\) means \(F_{\mathrm{opp}}x\in F_{\mathrm{opp}}\U\), which is equivalent to \(x\in\U\); hence \(\ker\delta=(N\cap\U)/\Pq\). Finally, Proposition~\ref{prop:supercenter-sandwich} gives \(\Zsup(\U)\subseteq N\cap\U\), while the reverse inclusion holds because \(N\subseteq\Zsup(U_K)\) and \(\U\cap\Zsup(U_K)=\Zsup(\U)\) (Section~\ref{sec:preliminaries}). Under the canonical identification \((\U/F_{\mathrm{opp}}\U)/\mathfrak s(\U/F_{\mathrm{opp}}\U)\simeq\U/\mathfrak m\U\), reduction modulo \(\mathfrak s\) gives \(\delta_{\mathfrak m}\).
\end{proof}

\section{Conductor lifts and opposite-pair coefficients}\label{sec:conductor-lifts}

Throughout this section we retain the \(\Zp\)-basis \((z_\nu)_{\nu\in\mathcal S_n}\) of Theorem~\ref{thm:hc-isomorphism-free-bases} together with the identification \(Q=N/\Pq\) of Proposition~\ref{prop:supercenter-sandwich}. At a diagonal maximal ideal \(\mathfrak m\supseteq(F_{\mathrm{opp}})\) with a single opposite pair of labels, we project conductor lifts to the Levi subsuperalgebra and extract a height-one PBW coefficient (meaning negative-root and positive-root heights both equal to \(1\), ignoring Cartan factors); the key step is cancelling the opposite-pair factor \(S_0=h_1+h_2\) in the polynomial ring before restricting to the opposite line \(S_0=0\), which recovers precisely the finite-difference operator \(\nabla\) of Section~\ref{sec:cartan-basis} on the opposite \(p\)-cycles, proving that \(\delta_{\mathfrak m}\) is injective and hence \(\Zsup(\U)=\Pq\) by Lemma~\ref{lem:lifting-injectivity-residue}.

Fix a tuple \(\boldsymbol{\beta}=(\beta_1,\ldots,\beta_n)\in\kk^n\) of pairwise distinct nonzero scalars satisfying
\[
\beta_1=1,\qquad \beta_2=-1,
\qquad
\beta_i+\beta_j\ne 0\quad\text{whenever }i<j\text{ and }\{i,j\}\ne\{1,2\}.
\]
Since \(\kk\) is infinite, such tuples are obtained inductively by choosing each spectator label \(\beta_j\) (\(j\geq 3\)) outside the finite set consisting of \(0\) and the previously chosen labels and their negatives. Define the maximal ideals
\[
\begin{aligned}
\mathfrak m&:=\bigl(Z_{ii}-\beta_i\ (1\leq i\leq n),\ Z_{ij}\ (1\leq i,j\leq n,\ i\ne j)\bigr)\subseteq\Zp,\\
\mathfrak m_A&:=\bigl(a_j-e_j(\beta_1,\ldots,\beta_n):1\leq j\leq n\bigr)\subseteq A.
\end{aligned}
\]
Because \(\iota(a_j)=c_j\) evaluates at \(\diag(\beta_1,\ldots,\beta_n)\) to \(e_j(\beta_1,\ldots,\beta_n)\), \(\mathfrak m_A\) is the kernel of the composite \(A\xrightarrow{\iota}\Zp\to\Zp/\mathfrak m=\kk\).

Consider the Artin--Schreier grid
\[
X_{\boldsymbol{\beta}}:=\bigl\{\alpha\in\kk^n\;\big|\;\alpha_i^p-\alpha_i=\beta_i\ (1\leq i\leq n)\bigr\}.
\]
For \(\alpha\in X_{\boldsymbol{\beta}}\) one has \((\alpha_1+\alpha_2)^p-(\alpha_1+\alpha_2)=0\). Exactly \(p\) of the \(p^2\) choices of \((\alpha_1,\alpha_2)\) satisfy \(\alpha_1+\alpha_2=0\). Fix \(a,x_3,\ldots,x_n\in\kk\) with \(a^p-a=1\) and \(x_j^p-x_j=\beta_j\) for \(j\geq3\), and set
\[
\Sigma:=\FF_p^{\,n-2},
\qquad
\mathbf t_\sigma:=(x_3+\sigma_3,\ldots,x_n+\sigma_n)
\qquad (\sigma\in\Sigma),
\]
where \(\Sigma\) consists of the single empty tuple when \(n=2\). The subsets
\[
C_\sigma:=\bigl\{(a+r,-a-r,\mathbf t_\sigma)\mid r\in\FF_p\bigr\}\subseteq X_{\boldsymbol{\beta}}
\qquad (\sigma\in\Sigma)
\]
are called the \emph{opposite \(p\)-cycles} of \(X_{\boldsymbol{\beta}}\).

\begin{lem}[The Cartan image at one opposite pair]
\label{lem:one-pair-cartan-image}
Evaluation on \(X_{\boldsymbol{\beta}}\) induces a \(\kk\)-algebra isomorphism
\[
B/\mathfrak m_A B\xrightarrow{\ \sim\ }\kk^{X_{\boldsymbol{\beta}}}.
\]
Under this isomorphism, the image of \(H\) consists precisely of the functions on \(X_{\boldsymbol{\beta}}\) that are constant on each opposite \(p\)-cycle \(C_\sigma\) and arbitrary at all remaining points.

Consequently, the additive quotient \(\mathcal D_{\boldsymbol{\beta}}:=B/(H+\mathfrak m_A B)\) is identified via restriction to the opposite cycles with
\[
\mathcal D_{\boldsymbol{\beta}}
\xrightarrow{\ \sim\ }
\bigoplus_{\sigma\in\Sigma}\bigl(\kk^{\FF_p}/\kk\cdot 1\bigr),
\qquad
[b]\longmapsto\bigl[r\mapsto b(a+r,-a-r,\mathbf t_\sigma)\bigr]_{\sigma\in\Sigma}.
\]
\end{lem}

\begin{proof}
We apply the same finite-set interpolation principle twice. Whenever a family of functions on a finite set \(Y\) separates points of \(Y\), picking for each \(y\ne x\) a function \(g_y\) in the family with \(g_y(x)\ne g_y(y)\) gives the indicator function
\[
\mathbf 1_{\{x\}}=\prod_{y\ne x}\frac{g_y-g_y(y)}{g_y(x)-g_y(y)}\in\kk^Y,
\]
so the family generates \(\kk^Y\) as a unital \(\kk\)-algebra.

Since each Artin--Schreier polynomial \(X^p-X-\beta_i\) has derivative \(-1\) and splits over \(\kk\), it has \(p\) distinct roots, so \(|X_{\boldsymbol{\beta}}|=p^n\). If two points of \(X_{\boldsymbol{\beta}}\) agree on \(e_1,\ldots,e_n\), their coordinate multisets coincide; applying \(x\mapsto x^p-x\) recovers the label \(\beta_i\) of each coordinate, and because the \(\beta_i\) are pairwise distinct, every coordinate must occupy the same position at both points. Hence \(e_1,\ldots,e_n\) separate \(X_{\boldsymbol{\beta}}\), so evaluation \(B\to\kk^{X_{\boldsymbol{\beta}}}\) is surjective and kills \(\mathfrak m_A B\). Since \(\dim_\kk(B/\mathfrak m_A B)=p^n\) by Lemma~\ref{lem:B-free-over-A}, the induced map \(B/\mathfrak m_A B\to\kk^{X_{\boldsymbol{\beta}}}\) is an isomorphism.

For each \(\alpha\in X_{\boldsymbol{\beta}}\), let \(\operatorname{red}(\alpha)\) be the multiset obtained from \(\alpha\) by deleting all pairs of opposite coordinates. At \(\alpha\), opposite-pair cancellation reduces the series \(Q_n(T)\) to
\[
F_\alpha(T):=\prod_{i=1}^n\frac{1+\alpha_iT}{1-\alpha_iT}=\frac{N_\alpha(T)}{D_\alpha(T)},
\]
where \(N_\alpha(T):=\prod_{c\in\operatorname{red}(\alpha)}(1+cT)\) and \(D_\alpha(T):=\prod_{c\in\operatorname{red}(\alpha)}(1-cT)\). Both \(N_\alpha\) and \(D_\alpha\) have constant term \(1\), and they are coprime since a common root would yield an opposite pair remaining in \(\operatorname{red}(\alpha)\). Because the factorization of \(D_\alpha\) determines \(\operatorname{red}(\alpha)\), uniqueness of reduced fractions normalized at \(0\) gives \(F_\alpha=F_{\alpha'}\iff\operatorname{red}(\alpha)=\operatorname{red}(\alpha')\). Hence whenever \(\operatorname{red}(\alpha)\ne\operatorname{red}(\alpha')\) there exists \(j\geq 1\) with \(q_j(\alpha)\ne q_j(\alpha')\), so \(\Gamma=\kk[q_m:m\geq 1\text{ odd}]\) separates the reduced-multiset classes on \(X_{\boldsymbol{\beta}}\).

Applying the interpolation formula on the set of classes produces, for each class \(C\), a polynomial in \(\Gamma\) restricting to \(\mathbf 1_C\) on \(X_{\boldsymbol{\beta}}\). Conversely, every \(q_j\) is constant on each reduced-multiset class and \(A\) is constant on \(X_{\boldsymbol{\beta}}\), so the image of \(H=A[\Gamma]\) consists precisely of the functions constant on each class.

For our chosen tuple \(\boldsymbol{\beta}\), opposite coordinates can occur only in positions \(1\) and \(2\), so the nontrivial equivalence classes are precisely the opposite cycles \(C_\sigma\), while all other points form singleton classes. Restricting functions in \(\kk^{X_{\boldsymbol{\beta}}}\) to the disjoint cycles \(C_\sigma\) and quotienting each by constants gives a surjection onto \(\bigoplus_{\sigma\in\Sigma}(\kk^{\FF_p}/\kk\cdot 1)\) whose kernel is exactly the image of \(H\). Composing with \(B/\mathfrak m_AB\xrightarrow{\sim}\kk^{X_{\boldsymbol{\beta}}}\) yields the stated description of \(\mathcal D_{\boldsymbol{\beta}}\).
\end{proof}

Next, we pass from \(\U\) to the Levi subalgebra adapted to the single opposite pair \(\{1,2\}\). Consider the ordered block partition \(\{1,2\},\{3\},\ldots,\{n\}\) and the corresponding Levi subsuperalgebra
\[
\mathfrak l:=\q(2)\oplus\q(1)^{\oplus(n-2)},
\]
with negative and positive off-block nilradicals \(\mathfrak u^-\) and \(\mathfrak u^+\). Let \(\operatorname{pr}\colon\U\to U(\mathfrak l)\) be the parabolic PBW projection along \(\mathfrak u^-\U+\U\mathfrak u^+\).

\begin{lem}[Parabolic PBW projection to the Levi subalgebra]
\label{lem:parabolic-levi-projection}
Set \(L:=U(\mathfrak l)\) and \(J:=\mathfrak u^-\U+\U\mathfrak u^+\).
\begin{enumerate}
\item The negative--Levi--positive ordered PBW monomials form a \(\kk\)-basis of \(\U\). The natural map \(L\to\U\) is injective, and \(\U=L\oplus J\), where \(J\) is spanned by the monomials with a nonempty negative or positive off-block part.
\item The projection \(\operatorname{pr}\colon\U\to L\) along \(J\) preserves parity, fixes \(1\), and is an \(L\)-bimodule homomorphism.
\item Using the triangular order \(1\prec 2\) inside \(\q(2)\) and letting \(\HC_{\mathfrak l}\colon L\to U(\h)\) be the Cartan projection within \(L\), we have \(\HC_{\mathfrak l}\circ\operatorname{pr}=\HC\).
\item If \(z\in\U\) is even and supercentral, then \(\operatorname{pr}(z)\) is even and supercentral in \(L\).
\end{enumerate}
\end{lem}

\begin{proof}
Clearly \(\mathfrak l,\mathfrak u^-,\mathfrak u^+\) are Lie subsuperalgebras with \([\mathfrak l,\mathfrak u^\pm]\subseteq\mathfrak u^\pm\). Just as in Lemma~\ref{lem:hc-over-R}\textup{(1)}, the PBW theorem gives \(\U=L\oplus J\) and shows that \(J\) is an \(L\)-bimodule, proving \textup{(1)--(2)}.

For \textup{(3)}, order the matrix basis as: negative off-block generators, then \(e_{21},\xi_{21}\), then Cartan generators, then \(e_{12},\xi_{12}\), and finally positive off-block generators. This is simultaneously a block order and a full triangular order: \(\operatorname{pr}\) discards monomials with off-block factors, and \(\HC_{\mathfrak l}\) then discards monomials with \(\q(2)\)-root factors, leaving precisely the global Cartan terms and establishing \(\HC_{\mathfrak l}\circ\operatorname{pr}=\HC\).

Finally, if \(z\in\U\) is even and supercentral, then \(\operatorname{pr}(z)\) is even and, for every \(a\in L\), the \(L\)-bimodule property gives \(a\operatorname{pr}(z)=\operatorname{pr}(az)=\operatorname{pr}(za)=\operatorname{pr}(z)a\), proving \textup{(4)}.
\end{proof}

By Proposition~\ref{prop:restricted-pbw}, the restricted PBW monomials in our block order form a \(\Zp\)-basis of \(\U\), and for any ideal \(\mathfrak a\subseteq\Zp\) their reductions form a \((\Zp/\mathfrak a)\)-basis of \(\U/\mathfrak a\U\).

To extract the height-one coefficient in the \(\q(2)\)-block, abbreviate
\[
e:=e_{12},\qquad f:=e_{21},\qquad E:=\xi_{12},\qquad F:=\xi_{21}.
\]
Fix the block PBW order: negative off-block generators first, then \((f,F,h_1,h_2,H_1,H_2,e,E)\), then \((h_3,H_3,\ldots,h_n,H_n)\), and finally positive off-block generators. Letting \(\Zp\) act on \(\kk\) via evaluation at \(\mathfrak m\), define for each \(\alpha\in X_{\boldsymbol{\beta}}\) the \(\Zp\)-linear functional \(\ell_\alpha\colon\U\to\kk\) on the restricted block PBW basis by
\[
\ell_\alpha\left(f\,h_1^{a_1}h_2^{a_2}H_1E\prod_{j=3}^n h_j^{a_j}\right):=\prod_{i=1}^n\alpha_i^{a_i}
\qquad (0\leq a_i<p),
\]
and \(\ell_\alpha(w):=0\) on every other restricted basis word \(w\). (Thus \(\ell_\alpha(fH_1E)=1\), whereas \(\ell_\alpha(f)=\ell_\alpha(H_1E)=0\).) For any \(c\in\mathfrak m\) and \(v,w\in\U\), centrality of \(c\) gives \(\ell_\alpha(vcw)=\ell_\alpha(cvw)=c(\mathfrak m)\ell_\alpha(vw)=0\), so \(\ell_\alpha\) vanishes on \(\mathfrak m\U\) and descends to a \(\kk\)-linear functional \(\bar\ell_\alpha\colon\U/\mathfrak m\U\to\kk\).

The formula also applies to unrestricted ordered PBW monomials. An off-diagonal even root exponent at least \(p\) contributes a factor \(Z_{ij}\in\mathfrak m\) and gives zero. Reducing the Cartan exponents by \(h_i^p=h_i+Z_{ii}\) preserves evaluation since \(\alpha_i^p-\alpha_i=\beta_i\). Thus \(\ell_\alpha\) reads the polynomial coefficient of \(f(\cdots)H_1E\) at \(\alpha\) after PBW ordering.

\begin{lem}[Global height-one coefficients in \(\q(2)\)]
\label{lem:q2-height-one-coefficients}
In \(U_2:=U(\q(2))\) with the order \((f,F,\allowbreak h_1,h_2,\allowbreak H_1,H_2,\allowbreak e,E)\), put \(S_0:=h_1+h_2\). Let \(z\in U_2\) be an even supercentral element with \(\HC(z)=\phi(h_1,h_2)\in\kk[h_1,h_2]\). Collecting the terms in the ordered PBW expansion of \(z\) whose negative and positive root parts are exactly \(f\) and \(E\), evenness of \(z\) implies that their sum has the form
\[
f\bigl(b_1(z)H_1+b_2(z)H_2\bigr)E,
\qquad b_1(z),b_2(z)\in\kk[h_1,h_2].
\]
Then in the polynomial ring \(\kk[h_1,h_2]\) one has
\[
b_2(z)=-b_1(z),
\qquad
S_0(h_1-h_2-1)b_1(z)=\phi(h_1-1,h_2+1)-\phi(h_1,h_2).
\]
\end{lem}

\begin{proof}
We compute in \(U_2\) before specialization. This allows us to cancel \(S_0=h_1+h_2\) in \(\kk[h_1,h_2]\) before restricting to the line \(S_0=0\). Put \(t:=h_1-h_2\) and \(K_0:=H_1-H_2\). The supercommutation relations of \(\q(2)\) give
\begin{gather*}
[e,f]=t,\qquad [e,F]=[E,f]=K_0,\qquad EF+FE=S_0,\\
K_0^2=S_0,\qquad H_i^2=h_i,\qquad H_1H_2=-H_2H_1,
\end{gather*}
together with \([e,E]=[f,F]=0\), \(E^2=F^2=0\), and the Cartan--negative relations
\begin{gather*}
[h_1,f]=-f,\qquad [h_2,f]=f,\qquad [h_1,F]=-F,\qquad [h_2,F]=F,\\
[H_1,f]=-F,\qquad [H_2,f]=F,\qquad H_iF+FH_i=f\quad (i=1,2).
\end{gather*}
In the ordered PBW basis \(f^mF^\nu h_1^ih_2^jH_1^{\epsilon_1}H_2^{\epsilon_2}e^\ell E^\eta\) (\(m,i,j,\ell\geq 0\), \(\nu,\epsilon_1,\epsilon_2,\eta\in\{0,1\}\)), the subalgebra \(U(\h)\) is free over \(\kk[h_1,h_2]\) on \(1,H_1,H_2,H_1H_2\).

Given an even supercentral \(z\in U_2\), write its PBW sectors with negative factor \(f\) and positive factor \(e\) or \(E\) as
\[
fA_ze+fB_zE,
\qquad B_z=b_1(z)H_1+b_2(z)H_2,
\]
where \(A_z\) is even and \(B_z\) is odd in \(U(\h)\). Let \(\pi_f\) be the projection extracting the Cartan coefficient of the sector with negative factor \(f\) and trivial positive factor. Equip \(U_2\) with the \(\ZZ\)-root grading in which \(\deg(e)=\deg(E)=1\), \(\deg(f)=\deg(F)=-1\), and \(\deg(\h)=0\). Because the sector read by \(\pi_f\) has root degree \(-1\), only the root-degree-\(0\) component of \(z\) can contribute to \(\pi_f([z,f])\) and \(\pi_f([z,F])\) (we do not assume \(z\) is homogeneous). Every PBW monomial in this component has equal positive and negative root heights, say \(d\).

Moving a single negative letter (\(f\) or \(F\)) from the right past a positive root word of height \(d\) can replace at most one positive letter by a Cartan bracket, and commuting that Cartan bracket left past the remaining \(d-1\) positive letters preserves their height \(d-1\) (since \([\h,\mathfrak n^+]\subseteq\mathfrak n^+\)). Left multiplication by \(f\) or \(F\) never lowers positive height. Hence no term of height \(d\geq 2\) survives \(\pi_f\). For \(d=1\), only the Cartan bracket survives, leaving the original negative letter intact on the left, which must therefore be \(f\). Height \(d=0\) contributes \(\HC(z)=\phi(h_1,h_2)\). Consequently, \(\pi_f([z,f])\) and \(\pi_f([z,F])\) depend solely on \(\phi\), \(fA_ze\), and \(fB_zE\).

Using \(\phi(h_1,h_2)f=f\phi(h_1-1,h_2+1)\) (and the same for \(F\)), set \(\Delta\phi:=\phi(h_1-1,h_2+1)-\phi(h_1,h_2)\). In \(zf-fz\), the height-\(0\) term contributes \(\Delta\phi\), while \(ef=fe+t\) and \(Ef=fE+K_0\) contribute \(A_zt\) and \(B_zK_0\); since \(z\) is even and central,
\[
0=\pi_f(zf-fz)=\Delta\phi+A_zt+B_zK_0.
\]
In \(zF-Fz\), the height-\(0\) term carries negative factor \(F\) and is killed by \(\pi_f\), while \(eF=Fe+K_0\) and \(EF=S_0-FE\) yield
\[
0=\pi_f(zF-Fz)=A_zK_0+B_zS_0.
\]
Multiplying the first equation on the right by \(K_0\) and subtracting \(t\) times the second eliminates \(A_z\) (using \(K_0^2=S_0\) and the centrality of \(t,S_0\) in \(U(\h)\)), leaving
\[
S_0(t-1)B_z=(\Delta\phi)K_0.
\]
Comparing the coefficients of \(H_1\) and \(H_2\) gives
\[
S_0(t-1)b_1(z)=\Delta\phi,
\qquad
S_0(t-1)b_2(z)=-\Delta\phi.
\]
Adding the two equations and cancelling the nonzero polynomial \(S_0(t-1)\) in the domain \(\kk[h_1,h_2]\) yields \(b_2(z)=-b_1(z)\), completing the proof.
\end{proof}

We now prove the detection theorem at the single opposite-pair maximal ideal \(\mathfrak m\).

\begin{thm}[Detection of the conductor defect at a single opposite pair]
\label{thm:single-opposite-pair-detection}
Let \(\mathfrak m\subseteq\Zp\) be the diagonal maximal ideal associated to any tuple \(\boldsymbol{\beta}\) of distinct nonzero labels with \(\beta_1=1\), \(\beta_2=-1\), and no other opposite pair. Then \(F_{\mathrm{opp}}\in\mathfrak m\). Setting \(S:=\Zp/(F_{\mathrm{opp}})\) and \(\mathfrak s:=\mathfrak m/(F_{\mathrm{opp}})\), the reduced conductor-defect map
\[
\delta_{\mathfrak m}\colon Q/\mathfrak sQ\longrightarrow\U/\mathfrak m\U
\]
of Corollary~\ref{cor:conductor-defect-map} is injective. Under the canonical identification \(Q/\mathfrak sQ\simeq\mathcal D_{\boldsymbol{\beta}}\), it is given by
\[
[b]\longmapsto\widetilde z_b+\mathfrak m\U,
\qquad
\widetilde z_b:=\beta^{-1}(\Phi b)\in C_q\subseteq\Pq
\qquad (b\in B).
\]
Consequently, \(\Pq=\Zsup(\U)\).
\end{thm}

\begin{proof}
\noindent\textbf{Step 1: Identification of \(Q/\mathfrak sQ\) and the formula for \(\delta_{\mathfrak m}\).}
For any \(b\in B\), Lemma~\ref{lem:opposite-pair-localization} gives \(\Phi b\in\Gamma\); since \(\beta=\HC|_{A_C}\) restricts to an isomorphism \(C_q\xrightarrow{\sim}\Gamma\) (Theorem~\ref{thm:hc-isomorphism-free-bases}), \(\widetilde z_b:=\beta^{-1}(\Phi b)\) lies in \(C_q\subseteq\Pq\) and satisfies
\[
\jmath_q(\widetilde z_b)=j_B(\Phi b)=F_{\mathrm{opp}}j_B(b)
\]
by Lemma~\ref{lem:pq-embedding-into-N}. Because \(\beta_1+\beta_2=0\), we have \(\Phi\in\mathfrak m_A\) and hence \(F_{\mathrm{opp}}\in\mathfrak m\). Since \(Q=N/\jmath_q(\Pq)\) is annihilated by \(F_{\mathrm{opp}}\), the map \(\Pq/\mathfrak m\Pq\to N/\mathfrak mN\) induced by \(\jmath_q\) has cokernel \(N/(\jmath_q(\Pq)+\mathfrak mN)=Q/\mathfrak sQ\).

As \(\iota(\mathfrak m_A)\subseteq\mathfrak m\) and both residue fields equal \(\kk\), \(j_B\) induces a homomorphism \(\overline{j_B}\colon B/\mathfrak m_AB\to N/\mathfrak mN\) carrying the \(A\)-basis \((e^{\mathbf r})\) of \(B\) to the \(\Zp\)-basis \((b_{\mathbf r})\) of \(N\); thus \(\overline{j_B}\) is an isomorphism. Since \(\jmath_q(z_\nu)=j_B(G_\nu)\) carries the \(\Zp\)-basis of \(\Pq\) to the image of the \(A\)-basis of \(H\), passing to quotients yields the isomorphism
\[
\mathcal D_{\boldsymbol{\beta}}=B/(H+\mathfrak m_AB)\xrightarrow{\ \sim\ }Q/\mathfrak sQ,
\qquad [b]\longmapsto[j_B(b)].
\]
Under \((\U/F_{\mathrm{opp}}\U)/\allowbreak\mathfrak s(\U/F_{\mathrm{opp}}\U)\simeq\U/\mathfrak m\U\), the relation \(\jmath_q(\widetilde z_b)=F_{\mathrm{opp}}j_B(b)\) shows that the map \(\delta_{\mathfrak m}\) of Corollary~\ref{cor:conductor-defect-map} takes the form
\[
\delta_{\mathfrak m}\colon\mathcal D_{\boldsymbol{\beta}}\longrightarrow\U/\mathfrak m\U,
\qquad [b]\longmapsto\widetilde z_b+\mathfrak m\U
\]
(in particular, \(\widetilde z_{b+c}+\mathfrak m\U=\widetilde z_b+\mathfrak m\U\) for all \(c\in H+\mathfrak m_AB\)). Moreover, for any \(\alpha\in X_{\boldsymbol{\beta}}\), \(\bar\ell_\alpha(\delta_{\mathfrak m}([b]))\) evaluates at \(\alpha\) the polynomial coefficient of \(H_1\) in the \(f(\cdots)E\)-sector of \(\widetilde z_b\).

\noindent\textbf{Step 2: Projection to the Levi subalgebra.}
For \(b\in B\), set \(y:=\operatorname{pr}(\widetilde z_b)\in U(\mathfrak l)\). By Lemma~\ref{lem:parabolic-levi-projection}, \(y\) is even and supercentral in \(U(\mathfrak l)\) with \(\HC_{\mathfrak l}(y)=\Phi b\). Expand \(y\) uniquely as \(y=\sum_{I\subseteq\{3,\ldots,n\}}y_I H_I\) with \(y_I\in U_2[h_3,\ldots,h_n]\) and \(H_I:=\prod_{i\in I}H_i\) in increasing order (\(H_\varnothing:=1\)). Since \(y\) is even, each \(y_I\) has parity \(|I|\bmod 2\); for any \(l\geq 3\), supercommutation of \(\q(1)_l\) with the remaining Levi summands gives \(H_l y_I=(-1)^{|I|}y_I H_l\), so \([H_l,y_IH_I]=y_I\bigl((-1)^{|I|}H_lH_I-H_IH_l\bigr)\) vanishes for \(l\notin I\) and equals \(\pm 2h_l y_I H_{I\setminus\{l\}}\) for \(l\in I\) regardless of the parity of \(|I|\). From \([H_l,y]=0\), \(p>2\), and injectivity of multiplication by \(h_l\) on \(U_2[h_3,\ldots,h_n]\), we obtain \(y_I=0\) for every nonempty \(I\). Thus
\[
y=\sum_\gamma y_\gamma h'^\gamma,
\qquad h'=(h_3,\ldots,h_n),\quad y_\gamma\in U_2=U(\q(2)).
\]
Because \(U_2[h_3,\ldots,h_n]\) is free over \(U_2\) on the even central monomials \(h'^\gamma\), every \(y_\gamma\) is even and supercentral in \(U_2\), and since \(\HC_{\mathfrak l}\) acts coefficientwise in \(h'\),
\[
\HC_{\q(2)}(y_\gamma)=[h'^\gamma](\Phi b)\in\kk[h_1,h_2].
\]
Each \(y_\gamma\) therefore satisfies the hypotheses of Lemma~\ref{lem:q2-height-one-coefficients}.

\noindent\textbf{Step 3: Global cancellation and evaluation on the grid.}
Define \(B_1(b):=\sum_\gamma b_1(y_\gamma)h'^\gamma\in\kk[h_1,\ldots,h_n]\). Since the spectator variables \(h'\) commute with \(U_2\), the \(f(\cdots)H_1E\)-terms of \(y\) sum to \(fB_1(b)H_1E\). Set \(S_0:=h_1+h_2\), \(t:=h_1-h_2\),
\[
(\tau b)(h_1,h_2,h'):=b(h_1-1,h_2+1,h'),
\qquad
G_{\mathrm{pair}}:=\prod_{\substack{i<j\\\{i,j\}\ne\{1,2\}}}(u_i+u_j).
\]
Because \(\tau\) fixes every \(u_i=h_i^p-h_i\) and \(u_1+u_2=S_0^p-S_0\), applying Lemma~\ref{lem:q2-height-one-coefficients} to each \(y_\gamma\) and summing yields
\[
S_0(t-1)B_1(b)=\tau(\Phi b)-\Phi b=(S_0^p-S_0)G_{\mathrm{pair}}(\tau b-b).
\]
Cancelling \(S_0\) in the polynomial domain \(\kk[h_1,\ldots,h_n]\) (which must be done before specializing to the opposite line where \(S_0=0\)) gives
\begin{equation}
(t-1)B_1(b)=(S_0^{p-1}-1)G_{\mathrm{pair}}(\tau b-b).
\label{eq:global-conductor-coefficient}
\end{equation}

Now evaluate at any grid point \(\alpha=(u,v,\mathbf t)\in X_{\boldsymbol{\beta}}\). Because every term in \(\widetilde z_b-y\in\mathfrak u^-\U+\U\mathfrak u^+\) contains an off-diagonal block factor and is annihilated by \(\ell_\alpha\), we have \(\bar\ell_\alpha(\delta_{\mathfrak m}([b]))=\ell_\alpha(y)=B_1(b)(u,v,\mathbf t)\). Put \(s:=u+v\) and \(w:=u-v-1\). From \(u^p-u=1\) and \(v^p-v=-1\) we obtain \(s^p-s=0\) (so \(s\in\FF_p\)) and \(w^p-w=2\ne 0\); hence \(w\ne 0\) everywhere on \(X_{\boldsymbol{\beta}}\), and \(1-s^{p-1}\) is the indicator function of the locus \(v=-u\). Meanwhile, \(G_{\mathrm{pair}}\) evaluates to the nonzero scalar
\[
\kappa_{\boldsymbol{\beta}}:=\prod_{j=3}^n(\beta_j^2-1)\prod_{3\leq i<j\leq n}(\beta_i+\beta_j)\ne 0.
\]
Substituting into \eqref{eq:global-conductor-coefficient} yields
\[
\bar\ell_\alpha\bigl(\delta_{\mathfrak m}([b])\bigr)
=(1-s^{p-1})\frac{\kappa_{\boldsymbol{\beta}}}{w}\bigl[b(u,v,\mathbf t)-b(u-1,v+1,\mathbf t)\bigr].
\]
The right-hand side vanishes off the opposite cycles. On \(C_\sigma\), write \(u=a+r\) and \(g_\sigma(r)=b(a+r,-a-r,\mathbf t_\sigma)\). The bracket is \(g_\sigma(r)-g_\sigma(r-1)=(\nabla b)(u-1,\mathbf t_\sigma)\), with nonzero prefactor \(\kappa_{\boldsymbol{\beta}}/(2u-1)\). If \(\delta_{\mathfrak m}([b])=0\), these differences vanish for every \(r\in\FF_p\) and every \(\sigma\). Translation by \(1\) is transitive on \(\FF_p\), so \(g_\sigma\) is constant. Lemma~\ref{lem:one-pair-cartan-image} now gives \(b\in H+\mathfrak m_AB\), proving injectivity.

\noindent\textbf{Step 4: Global equality.}
By Corollary~\ref{cor:conductor-defect-map}, \(\delta\colon Q\to\U/F_{\mathrm{opp}}\U\) is an \(S\)-linear map from a finitely generated torsion-free \(S\)-module to a finite free \(S\)-module whose reduction at \(\mathfrak s\) is the injection \(\delta_{\mathfrak m}\). Lemma~\ref{lem:lifting-injectivity-residue} therefore implies that \(\delta\) is injective, and since \(\ker\delta=\Zsup(\U)/\Pq\) (Corollary~\ref{cor:conductor-defect-map}), we conclude that \(\Zsup(\U)=\Pq\).
\end{proof}

\section{Determination of the supercenter}\label{sec:supercenter}

\begin{proof}[Proof of Theorem~\ref{thm:main}]
For \(n=1\), Proposition~\ref{prop:supercenter-basic} shows that \(\Zsup(U(\q(1)))=\kk[h_1]\) is a free \(\Zp\)-module of rank \(p\) with basis \(1,h_1,\ldots,h_1^{p-1}\). By Proposition~\ref{prop:integral-q-lifts}, \(\widehat q_1=2h_1\); since \(2\in\kk^\times\) and \(1<p=np\), the element \(\widehat q_1\) already generates \(\kk[h_1]\), establishing the theorem in rank one.

Now assume \(n\geq 2\). Theorem~\ref{thm:single-opposite-pair-detection} establishes the equality \(\Zsup(\U)=\Pq\), so the \(\Zp\)-basis \((z_\nu)_{\nu\in\mathcal S_n}\) of \(\Pq\) constructed in Theorem~\ref{thm:hc-isomorphism-free-bases} is a free \(\Zp\)-basis of \(\Zsup(\U)\) of rank \(|\mathcal S_n|=p^n\). Finally, Corollary~\ref{cor:supercenter-domain-degree} shows that \(\Zsup(\U)\) is a purely even commutative integral domain, and Corollary~\ref{cor:finite-q-truncation} gives the truncated generating set \(\Pq=\Zp[\widehat q_j:1\leq j<np,\ j\text{ odd}]\).
\end{proof}

\begin{cor}[Harish--Chandra image and \(G\)-invariants of the supercenter]
Let \(n\geq 2\), retain the notation of Sections~\ref{sec:cartan-basis}--\ref{sec:hc-isomorphism}, and write \(I_{\mathrm{off}}:=(Z_{ij}:i\ne j)\subseteq\Zp\) and \(A_{\mathrm{diag}}:=\kk[u_1,\ldots,u_n]\). Then the Harish--Chandra image of the supercenter is
\[
\Zsup(\U)/I_{\mathrm{off}}\Zsup(\U)\simeq\HC\bigl(\Zsup(\U)\bigr)=A_{\mathrm{diag}}[q_j:1\leq j<np,\ j\text{ odd}],
\]
and under matrix conjugation (Setup~\ref{setup:conjugation-invariance}) one has \((\Zp)^G=R_{\mathrm{ad}}\), \(\Zsup(\U)^G=A_C\), and
\[
\HC\bigl(\Zsup(\U)^G\bigr)=\HC\bigl(\Zsup(\U)\bigr)\cap B=H.
\]
\end{cor}

\begin{proof}
Since \(\Zsup(\U)=\Pq\) by Theorem~\ref{thm:main}, the first display follows directly from the kernel computation at the end of the proof of Theorem~\ref{thm:hc-isomorphism-free-bases} and Corollary~\ref{cor:finite-q-truncation}. For any \(o\in(\Zp)^G\), conjugation by permutation matrices permutes diagonal entries, so \(\bar o:=\HC(o)\in A_{\mathrm{diag}}\) is symmetric in \(u_1,\ldots,u_n\) and hence lies in \(A\); Lemma~\ref{lem:conjugation-invariant-hc} then gives \(o=\iota(\bar o)\), whence \((\Zp)^G=R_{\mathrm{ad}}\). Since \(G\) fixes each \(z_\nu\), the free basis in Theorem~\ref{thm:hc-isomorphism-free-bases} yields \(\Zsup(\U)^G=A_C\) and \(\HC(\Zsup(\U)^G)=\HC(\Zsup(\U))\cap B=H\).
\end{proof}

\end{document}